\documentclass[12pt]{article}
\usepackage[margin=1in]{geometry}
\usepackage{amssymb,amsfonts,amsmath,amscd,amsthm,amsxtra}
\usepackage[table, dvipsnames]{xcolor}
\usepackage{caption}
\usepackage{array}
\usepackage{graphicx,tikz, pgf}
\usepackage{calc}
\usepackage{float}
\usepackage{subcaption}
\usepackage{mathrsfs}
\usepackage{enumerate}
\usepackage{bm}
\usepackage{fancyhdr}
\usepackage{hyperref}
\hypersetup{colorlinks=true,linkcolor=blue,citecolor=blue,urlcolor=blue,
  pdftitle={Squarefree powers of edge ideals of threshold graphs},
  pdfauthor={Uzair Rafiq Shah and Bilal Ahmad Wani},
  pdfsubject={MSC2020: Primary 13D02, 13F55; Secondary 05E40, 05C70},
  pdfkeywords={Squarefree power, edge ideal, threshold graph, squarefree strongly stable ideal, Krull dimension, Cohen-Macaulay ring, Betti numbers, v-number},
  pdfcreator={},
  pdfproducer={}}

\usepackage{titlesec}
\titleformat{\section}[runin]{\normalfont\normalsize\bfseries}{\thesection.}{0.6em}{}[.]
\titlespacing*{\section}{0pt}{0.9\baselineskip}{0.6em}
\titleformat{name=\section,numberless}{\normalfont\normalsize\bfseries}{}{0pt}{}
\titlespacing*{name=\section,numberless}{0pt}{0.9\baselineskip}{0.3em}
\titleformat{\subsection}[runin]{\normalfont\normalsize\bfseries}{\thesubsection.}{0.6em}{}[.]
\titlespacing*{\subsection}{0pt}{0.65\baselineskip}{0.6em}
\titleformat{name=\subsection,numberless}[runin]{\normalfont\normalsize\bfseries}{}{0pt}{}[.]
\titlespacing*{name=\subsection,numberless}{0pt}{0.65\baselineskip}{0.6em}

\makeatletter
\def\thm@space@setup{%
  \thm@preskip=4\p@\@plus2\p@\@minus2\p@
  \thm@postskip=\thm@preskip}
\renewenvironment{proof}[1][\proofname]{\par
  \pushQED{\qed}%
  \normalfont \topsep3\p@\@plus2\p@\@minus\p@\relax
  \trivlist
  \item[\hskip\labelsep\itshape#1\@addpunct{.}]\ignorespaces
}{\popQED\endtrivlist\@endpefalse}
\def\@listI{\leftmargin\leftmargini
  \parsep 2\p@\@plus\p@\@minus\p@
  \topsep 3\p@\@plus2\p@\@minus2\p@
  \itemsep 2\p@\@plus\p@\@minus\p@}
\let\@listi\@listI
\def\@listii{\leftmargin\leftmarginii \labelwidth\leftmarginii
  \advance\labelwidth-\labelsep
  \topsep 2\p@\@plus\p@\@minus\p@
  \parsep 1\p@\@plus\p@\@minus\p@
  \itemsep \parsep}
\g@addto@macro\normalsize{%
  \abovedisplayskip 6\p@\@plus3\p@\@minus3\p@
  \abovedisplayshortskip \z@\@plus3\p@
  \belowdisplayshortskip 4\p@\@plus3\p@\@minus2\p@
  \belowdisplayskip \abovedisplayskip}
\makeatother

\newtheorem{theorem}{Theorem}[section]
\newtheorem{lemma}[theorem]{Lemma}

\newtheorem{corollary}[theorem]{Corollary}

\theoremstyle{definition}

\newtheorem{definition}[theorem]{Definition}
\newtheorem{conjecture}[theorem]{Conjecture}

\DeclareMathOperator{\pd}{pd}
\DeclareMathOperator{\reg}{reg}
\DeclareMathOperator{\depth}{depth}

\newcommand{\KK}{\mathbb{K}}
\newcommand{\supp}{\operatorname{supp}}
\newcommand{\rk}{\operatorname{rk}}
\newcommand{\iso}{\iota}
\newcommand{\Mk}{\mathcal{M}}
\newcommand{\vnum}{\operatorname{v}}
\newcommand{\Ass}{\operatorname{Ass}}

\newenvironment{restate}[2]{\par\medskip\noindent\textbf{#1~\ref{#2}.}\ \itshape\ignorespaces}{\par\medskip}

\tikzset{
  zero/.style={circle,draw=black,thick,fill=white,inner sep=0pt,minimum size=7pt},
  one/.style={circle,draw=black,thick,fill=black!80,inner sep=0pt,minimum size=7pt},
  edge/.style={black!55,thin},
  medge/.style={blue!70!black,line width=2pt},
  lab/.style={font=\footnotesize}
}

\title{Squarefree Powers of Edge Ideals of Threshold Graphs}
\author{Uzair Rafiq Shah$^{a}$\footnote{Corresponding author.}\hspace{0.5cm}and Bilal Ahmad Wani$^{b}$}
\date{\footnotesize $^{a,b}$Department of Mathematics, National Institute of Technology Srinagar, Hazratbal, Srinagar 190006, Jammu and Kashmir, India\\[2pt]
	 $^{a}$shahuzair1909@gmail.com \quad
    $^{b}$bilalwanikmr@gmail.com}

\begin{document}
\maketitle

\pagestyle{fancy}
\fancyhf{}
\fancyhf[OHC]{U. R. Shah and B. A. Wani}
\fancyhf[EHC]{Squarefree powers and threshold graphs}
\fancyfoot[C]{\thepage}
\renewcommand{\headrulewidth}{0pt}

\begin{abstract}
\noindent
Let $G$ be a threshold graph, $I(G)$ be its edge ideal in a polynomial ring $S$, and for
$1\le k\le\nu(G)$ let $I(G)^{[k]}$ be the $k$-th squarefree power of $I(G)$, where $\nu(G)$ is the
matching number of $G$. In this paper, we establish a closed formula for the Krull dimension of
$S/I(G)^{[k]}$ in terms of the binary string of $G$, and deduce that $S/I(G)^{[k]}$ is
Cohen--Macaulay if and only if $k\ge\kappa(G)$ for an explicit integer $\kappa(G)$. In
particular, for threshold graphs we determine which squarefree powers are Cohen--Macaulay, a
problem posed by Ghosh and Selvaraja. For an equigenerated squarefree strongly stable ideal $I$,
we show that all nonzero squarefree powers of $I$ are squarefree strongly stable with respect to
the same order as $I$, and we compute their graded Betti numbers, their depth and their
v-numbers, which equal their initial degrees minus one. As a consequence, the normalized depth
function of $I$ is non-decreasing, and the Cohen--Macaulayness of $S/I^{[k]}$ reduces to an
explicit combinatorial condition on the generators of $I$.

\medskip
\noindent
\textbf{2020 Mathematics Subject Classification:} 13D02, 13F55, 05E40, 05C70\\
\textbf{Key words:} squarefree power, edge ideal, threshold graph, squarefree strongly stable ideal, Krull dimension, Cohen-Macaulay ring, Betti numbers, v-number.
\end{abstract}

\section{Introduction}\label{sec:intro}

Let $\KK$ be a field and $S=\KK[x_1,\dots,x_n]$ be the polynomial ring in $n$ variables over
$\KK$. Let $G$ be a finite simple graph on the vertex set $V(G)=\{v_1,\dots,v_n\}$ and
$I(G)=(x_ix_j:\{v_i,v_j\}\in E(G))\subset S$ be the edge ideal of $G$. For a squarefree
monomial ideal $I\subset S$ and an integer $k\ge1$, the \emph{$k$-th squarefree power} of $I$,
denoted by $I^{[k]}$, is the ideal generated by the squarefree monomials in $I^k$. The minimal
monomial generators of $I(G)^{[k]}$ correspond to the matchings of $G$ of size $k$, and hence
$I(G)^{[k]}\neq0$ if and only if $1\le k\le\nu(G)$, where $\nu(G)$ denotes the matching number
of $G$.

Bigdeli, Herzog and Zaare-Nahandi~\cite{BHZ} introduced squarefree powers of edge ideals and
showed that the last nonzero squarefree power $I(G)^{[\nu(G)]}$ always has linear quotients. A systematic study of
these ideals was started by Erey, Herzog, Hibi and Saeedi Madani~\cite{EHHS1}. With
$\nu_1(G)$ denoting the size of a largest induced matching of $G$, they obtained the lower bound
$\reg(I(G)^{[k]})\ge k+\nu_1(G)$ when $1\le k\le\nu_1(G)$ and asked whether the upper bound
$\reg(I(G)^{[k]})\le k+\nu(G)$ is true in the whole range $1\le k\le\nu(G)$. Seyed Fakhari proved this
inequality for several classes of graphs~\cite{Fakhari2} and studied it further in
\cite{Fakhari3}. The case of forests was studied by
Erey and Hibi~\cite{EH}. In~\cite{EHHS2}, the same four authors showed that, when the
complement of $G$ is chordal, every $I(G)^{[k]}$ has linear quotients. In the same paper they
attached to each squarefree monomial ideal $I$ its normalized depth function
\[
g_I(k)=\depth\bigl(S/I^{[k]}\bigr)-(d_k-1),\qquad 1\le k\le\nu(I),
\]
where $d_k$ is the smallest degree of a nonzero element of $I^{[k]}$ and $\nu(I)$ is the largest
$k$ with $I^{[k]}\neq0$ and they conjectured~\cite{EHHS2}:

\begin{conjecture}\label{conj:EHHS}
Let $I$ be a squarefree monomial ideal. Then $g_I$ is a non-increasing function.
\end{conjecture}

Ficarra, Herzog and Hibi~\cite{FHH} studied the behaviour of $g_I$ under products and sums,
and determined the cochordal graphs $G$ with $g_{I(G)}(1)=1$. Seyed Fakhari~\cite{Fakhari1}
constructed a squarefree monomial ideal with an increasing normalized depth function and
hence Conjecture~\ref{conj:EHHS} is not true in general. For edge ideals the conjecture is still
open and it holds for several classes of graphs~\cite{CFL,DRS}. Ficarra and Moradi
gave a characterization of the edge ideals with a Cohen-Macaulay last squarefree
power~\cite[Theorem 1.8]{FM} and classified the chordal graphs all of whose squarefree powers
are Cohen-Macaulay~\cite[Theorem 3.1]{FM}. Ghosh and Selvaraja~\cite{GS} proposed, for a fixed
graph $G$, to find exactly those $k$ such that $I(G)^{[k]}$ is Cohen-Macaulay and studied this
problem for whisker graphs. Apart from $K_2$, no whisker graph is a threshold graph, since every
whisker graph with four or more vertices contains an induced $P_4$ or $2K_2$. Related results appear in~\cite{CF,DRS}.

This paper is about threshold graphs. Starting from a single vertex, one obtains every
threshold graph by adding vertices one at a time, each new vertex being joined to none or to all
of the earlier ones.
Chv\'atal and Hammer~\cite{CH} characterized threshold graphs as the graphs without induced
$2K_2$, $C_4$ and $P_4$ and the threshold graphs are exactly the shifted
graphs~\cite{CN1,Kl,NR}. The complement of a threshold graph is again threshold and so it is
chordal. Hence~\cite[Corollary 3.2]{EHHS2} gives linear quotients for every $I(G)^{[k]}$. Corso and Nagel~\cite{CN1,CN2} and also Nagel and Reiner~\cite{NR}, computed the
graded Betti numbers of $I(G)$. Betti numbers and other homological invariants of edge ideals of
complete split-like graphs and of graphs associated with groups and rings were studied
in~\cite{Rat,RIP,RW}. What makes threshold graphs
tractable is that their vicinal preorder is total. Hence one explicit order makes their edge
ideals squarefree strongly stable and this property passes to all squarefree
powers. The squarefree powers of joins and cones, including those of complete split graphs,
which are special threshold graphs, were studied in~\cite{WS}.

Each threshold graph with $n$ vertices is determined by a binary string $b=b_1\cdots b_n$ and
we denote it by $G_b$. Let $G=G_b$ have at
least one edge and let $\lambda$ be the largest index with $b_\lambda=1$. Let $Z'$ be the set
of indices $\sigma\le\lambda$ with $b_\sigma=0$, which are exactly the non-isolated zero vertices,
and for $\sigma\in Z'$ let $z'(\sigma)$ denote how many elements of $Z'$ are at least $\sigma$.
Set
\[
\kappa(G)=\max_{\sigma\in Z'}\Bigl(z'(\sigma)+\Bigl\lfloor\frac{\sigma}{2}\Bigr\rfloor\Bigr).
\]
The main result of the paper is the following.

\begin{restate}{Theorem}{thm:kappa}
Let $G$ be a threshold graph and let $1\le k\le\nu(G)$. Then $S/I(G)^{[k]}$ is Cohen-Macaulay
if and only if $k\ge\kappa(G)$.
\end{restate}

Consequently, the values of $k$ giving a Cohen-Macaulay ring $S/I(G)^{[k]}$ form the interval
$[\kappa(G),\nu(G)]$, which is empty exactly when $\kappa(G)>\nu(G)$. Moreover, every pair of
positive integers occurs as $(\kappa(G),\nu(G))$ for some threshold graph $G$. Thus the range problem of~\cite{GS} has a complete answer for
threshold graphs. For threshold graphs, it recovers the results of Herzog, Hibi
and Zheng~\cite{HHZ} for $k=1$ and of Ficarra and Moradi~\cite[Theorems 1.8 and 3.1]{FM} for the
last squarefree power and for the property that all squarefree powers are Cohen-Macaulay.

For a threshold graph $G$ with $\iso(G)$ isolated vertices, we have
$\depth(S/I(G)^{[k]})=2k-1+\iso(G)$ for $1\le k\le\nu(G)$. When $G$ has no
isolated vertices, this follows from~\cite[Corollary 2.6]{EHHS2} and isolated vertices only
adjoin free variables. Consequently, whether $S/I(G)^{[k]}$ is
Cohen-Macaulay is decided by its Krull dimension, that is, by the maximum of $|W|$ over all
$W\subseteq V(G)$ for which $G[W]$ has no $k$-matching. To compute this dimension, we first find
the matching number of each induced subgraph of a threshold graph. We prove that
$\nu(G_b[A])=\lfloor(|A|-D(A))/2\rfloor$ for every vertex set $A$, where the deficiency $D(A)$ is the largest excess of zero vertices over one vertices in a
terminal segment of $A$.
The proof applies the deficiency version of Hall's theorem to the chain graph formed by the
edges between the zero vertices and the one vertices of $A$. Using this formula, we obtain a
closed expression for $\dim S/I(G)^{[k]}$ in terms of the binary string and the
characterization of the Cohen-Macaulay squarefree powers follows by comparing it with the
depth. We also construct, for each non-isolated zero vertex $v_\sigma$, an explicit vertex set
without $k$-matchings, showing that $S/I(G)^{[k]}$ fails to be Cohen-Macaulay when
$k<z'(\sigma)+\lfloor\sigma/2\rfloor$.

The homological results hold more generally for equigenerated squarefree strongly stable
ideals and we prove them in that setting. For such an ideal $I$, we first show that every
nonzero squarefree power $I^{[k]}$ is again squarefree strongly stable for the same linear order
as $I$. A formula of Aramova, Herzog and Hibi~\cite{AHH} then yields the depth and the graded
Betti numbers of each $I^{[k]}$ and shows that $g_I$ is non-decreasing. Thus the
conjecture of Erey, Herzog, Hibi and Saeedi Madani holds for $I$ if and only if $g_I$ is
constant. An example on seven vertices, given by the facet ideal of a pure shifted complex,
shows that the increase found by Seyed
Fakhari~\cite{Fakhari1} already occurs in this class. Since the depth of $S/I^{[k]}$ is known,
its Cohen-Macaulay property reduces to an explicit combinatorial condition on the generators
of $I$. We also prove that $\vnum(I)$ is equal to $\alpha(I)-1$, which is the lower bound of
Ficarra~\cite[Proposition 2.2]{Fic} and hence $\vnum(I^{[k]})=k\,\alpha(I)-1$ for
$1\le k\le\nu(I)$.
Finally, we return to threshold graphs. We show that all the ideals $I(G)^{[k]}$ are squarefree
strongly stable for one explicit order on the vertices, the vicinal order. As a result, their
graded Betti numbers can be computed by a recursion in $O(n^2k^2)$ arithmetic operations. We
also get $\vnum(I(G)^{[k]})=2k-1$ and for $k=1$ this is contained in~\cite[Theorem 5.1]{Fic}.

The paper is organized as follows. In Section~\ref{sec:prelim}, we recall the necessary
background on squarefree powers, squarefree strongly stable ideals and threshold graphs. In Section~\ref{sec:suffix}, we compute the
matching numbers of all induced subgraphs of a threshold graph from its binary string. In
Section~\ref{sec:stable}, we treat equigenerated squarefree strongly stable ideals and compute
the Betti numbers, depth and v-numbers of their squarefree powers, together with a
Cohen-Macaulay criterion. These results are applied to threshold graphs in
Section~\ref{sec:threshold}. Section~\ref{sec:CM} contains the formula for
$\dim S/I(G)^{[k]}$ and the classification of the Cohen-Macaulay rings $S/I(G)^{[k]}$ for
threshold graphs $G$.

\section{Preliminaries}\label{sec:prelim}

Throughout this paper, $\KK$ denotes a field, $S=\KK[x_1,\dots,x_n]$ and
$[n]=\{1,\dots,n\}$. For integers $a$ and $c$ we write $[a,c]=\{t\in\mathbb Z:a\le t\le c\}$,
so that $[a,c]=\emptyset$ if $a>c$.

Graphs are finite and simple. The vertex and edge sets of a graph $G$ are $V(G)$ and $E(G)$,
and $N_G(v)=\{u\in V(G):\{u,v\}\in E(G)\}$ is the neighborhood of $v\in V(G)$. A vertex $v$ with
$N_G(v)=\emptyset$ is isolated and $\iso(G)$ counts such vertices. By $G[A]$ we mean the
subgraph induced on $A\subseteq V(G)$. Matchings are sets of pairwise disjoint edges,
$k$-matchings are matchings with $k$ edges and $\nu(G)$ is the largest $k$ such that $G$ has a
$k$-matching. For a matching $M$, the vertices lying on edges of $M$ form the set $V(M)$. We
call $A\subseteq V(G)$ matchable if $G[A]$ admits a perfect matching and put
\[
\Mk_k(G)=\{A\subseteq V(G):|A|=2k\text{ and }A\text{ is matchable}\}.
\]
We call a bipartite graph with parts $X$ and $Y$ a chain graph, or a Ferrers graph, if any two
vertices of $X$ have neighbor sets that are comparable under inclusion.

For a monomial ideal $I\subset S$, $G(I)$ is the minimal monomial generating set and
$\alpha(I)$ is the initial degree of $I$. We put $\supp(u)=\{i:x_i\text{ divides }u\}$ for a
monomial $u$ and $x^A=\prod_{i\in A}x_i$ for $A\subseteq[n]$. For a finitely generated graded
$S$-module $M$, we use the standard notation
$\beta_{i,j}(M)=\dim_\KK\operatorname{Tor}_i^S(M,\KK)_j$, $\beta_i(M)=\sum_j\beta_{i,j}(M)$,
$\pd(M)=\max\{i:\beta_i(M)\neq0\}$ and $\reg(M)=\max\{j-i:\beta_{i,j}(M)\neq0\}$ for the graded
Betti numbers, the total Betti numbers, the projective dimension and the Castelnuovo-Mumford
regularity, see~\cite{HHbook}. A graded ideal $I$ generated in degree $d$ is said to have a
$d$-linear resolution if $\beta_{i,j}(I)$ vanishes for $j\neq i+d$. If $I\neq S$ is graded, the
inequality $\depth(S/I)\le\dim S/I$ holds and $S/I$ is Cohen-Macaulay in case of equality. The
Auslander-Buchsbaum formula reads $\depth(S/I)=n-\pd(S/I)$. If $0\neq I\neq S$, then
$\pd(S/I)=\pd(I)+1$ and also $\reg(S/I)=\reg(I)-1$.

Let $I\subset S$ be graded, with set of associated primes $\Ass(S/I)$. Following Jaramillo and Villarreal~\cite{JV}, for $\mathfrak p\in\Ass(S/I)$ we set
\[
\vnum_{\mathfrak p}(I)=\min\{\deg f:f\in S\text{ is homogeneous and }(I:f)=\mathfrak p\},
\]
and $\vnum(I)=\min\{\vnum_{\mathfrak p}(I):\mathfrak p\in\Ass(S/I)\}$ is called the v-number
of $I$. If $I$ is monomial, every $\mathfrak p\in\Ass(S/I)$ is generated by some of the
variables.

Let $\Delta$ be a family of subsets of $[n]$ which contains all singletons and contains, with
each member, all its subsets. Such a $\Delta$ is a simplicial complex on $[n]$. The facets of
$\Delta$ are its maximal members and $\Delta$ is pure when its facets have equal cardinality.
The ideals $F(\Delta)=(x^F:F\text{ is a facet of }\Delta)$ and
$I_\Delta=(x^F:F\subseteq[n],\ F\notin\Delta)$ are the facet ideal and the Stanley-Reisner
ideal of $\Delta$. Moreover, $\dim S/I_\Delta=\max\{|F|:F\in\Delta\}$,
see~\cite[Chapter 6]{HHbook}.

By~\cite{BHZ,EHHS1}, for a squarefree monomial ideal $I$ the minimal generators of $I^{[k]}$
are the products $u_1\cdots u_k$ with $u_1,\dots,u_k\in G(I)$ pairwise coprime. If, moreover,
all elements of $G(I)$ have degree $d$, these products are squarefree of degree $kd$, none
divides another and so
\begin{equation}\label{eq:gens-general}
G\bigl(I^{[k]}\bigr)=\{x^{F_1\sqcup\cdots\sqcup F_k}:F_i\in\{\supp u:u\in G(I)\}
\text{ pairwise disjoint}\}.
\end{equation}
In particular, identifying the vertex $v_i$ with $i$, we get
$G(I(G)^{[k]})=\{x^{A}:A\in\Mk_k(G)\}$. Thus every generator of $I(G)^{[k]}$ has degree $2k$ and
$g_{I(G)}(k)=\depth(S/I(G)^{[k]})-(2k-1)$. Since $\nu(G[F])\ge k$ holds exactly when
$F\subseteq V(G)$ contains $V(M)$ for some $k$-matching $M$, we see, as in~\cite{EHHS2}, that
$\{F\subseteq V(G):\nu(G[F])\le k-1\}$ is the Stanley-Reisner complex of $I(G)^{[k]}$.
Consequently,
\begin{equation}\label{eq:dim}
\dim S/I(G)^{[k]}=\max\{|F|:F\subseteq V(G),\ \nu(G[F])\le k-1\}.
\end{equation}

A preorder on a set is a reflexive and transitive relation and it is total if any two elements
are comparable. A linear extension of a preorder $\preceq$ on $V$ is a linear order $<$ on $V$
such that $u<w$ whenever $u\preceq w$ and $w\not\preceq u$.

\begin{definition}\label{def:shifted}
Let $(V,<)$ be a finite linearly ordered set. We say that a family $\mathcal F$ of
subsets of $V$ is shifted with respect to $<$ if $(A\setminus\{q\})\cup\{p\}\in\mathcal F$ whenever
$A\in\mathcal F$, $q\in A$, $p\in V\setminus A$ and $q<p$. Now let $<$ be a linear order
on $[n]$. An equigenerated squarefree monomial ideal
$I\subset S$ is said to be squarefree strongly stable with respect to $<$ if $\{\supp(u):u\in G(I)\}$ is shifted with respect to $<$. Similarly, we call a
simplicial complex on $[n]$ shifted with respect to $<$ if its faces form a shifted family with
respect to $<$.
\end{definition}

Relabelling the variables so that the $r$-th element of $[n]$ with respect to $<$ becomes
$x_{n+1-r}$ turns Definition~\ref{def:shifted} into the squarefree strong stability of Aramova,
Herzog and Hibi~\cite{AHH}. For nonempty $A\subseteq[n]$, we write $\rho(A)$ for the position
of the $<$-smallest element of $A$. After relabelling,
$\max\{i:x_i\text{ divides }x^A\}=n+1-\rho(A)$.

\begin{lemma}[{\cite{AHH}, see also~\cite[Corollary 1.12]{EHQ}}]\label{lem:AHH}
Let $I\subset S$ be a nonzero squarefree monomial ideal generated in degree $d$ which is
squarefree strongly stable with respect to a linear order $<$ on $[n]$. Then $I$ has a
$d$-linear resolution and
\[
\beta_{i,i+d}(I)=\sum_{u\in G(I)}\binom{n+1-\rho(\supp u)-d}{i}\quad\text{for all } i\ge0.
\]
In particular, the Betti numbers of $I$ do not depend on $\KK$.
\end{lemma}

Since $\supp u$ has $d$ elements of position at least $\rho(\supp u)$, we have
$n+1-\rho(\supp u)-d\ge0$ for all $u\in G(I)$. Hence Lemma~\ref{lem:AHH} gives
\begin{equation}\label{eq:pd}
\pd(I)=n+1-d-\min\{\rho(\supp u):u\in G(I)\}.
\end{equation}

\begin{definition}\label{def:threshold}
Let $b=b_1\cdots b_n\in\{0,1\}^n$ with $b_1=0$. The threshold graph $G_b$ has vertices
$v_1,\dots,v_n$, which we identify with $1,\dots,n$ and edge set
\[
E(G_b)=\bigl\{\{v_i,v_j\}:1\le i<j\le n\text{ and }b_j=1\bigr\}.
\]
The string $b$ is called the binary string of $G_b$ and a graph isomorphic to some $G_b$ is
called a threshold graph. We set $Z=\{i:b_i=0\}$, $O=\{i:b_i=1\}$, $s=|Z|$ and $\ell=|O|$. The
elements of $Z$ are the zero vertices and those of $O$ are the one vertices.
\end{definition}

One obtains $G_b$ by adding $v_1,\dots,v_n$ in this order, where $v_j$ is isolated when it is
added if $b_j=0$ and is joined to $v_1,\dots,v_{j-1}$ if $b_j=1$. Since
the first letter of $b$ does not affect the graph, the assumption $b_1=0$ is not a restriction.
For $n\ge2$, if $b_n=0$ then $G_b$ has an isolated vertex and if $b_n=1$ then $G_b$ has a
vertex adjacent to all other vertices, but $G_b$ cannot have both and deleting such a vertex from $G_b$ gives the graph
$G_{b_1\cdots b_{n-1}}$. Hence, by induction on $n$, the binary string $b$ with $b_1=0$ is determined by
the isomorphism class of $G_b$ and all the invariants defined below in terms of $b$ depend only
on the graph.
It is clear from Definition~\ref{def:threshold} that
\begin{equation}\label{eq:nbhd}
\begin{gathered}
N_{G_b}(v_i)=\{v_t:t>i,\ b_t=1\}\ \ (i\in Z),\\
N_{G_b}(v_j)=\{v_t:t<j\}\cup\{v_t:t>j,\ b_t=1\}\ \ (j\in O).
\end{gathered}
\end{equation}
Hence $O$ is a clique, $Z$ is independent and a zero vertex $v_i$ is isolated if and
only if $b_t=0$ for all $t>i$. Since $b_1=0$, every one vertex $v_j$ is adjacent to $v_1$ and
hence no one vertex is isolated. Consequently, if $G_b$ has an edge, then
\begin{equation}\label{eq:isolated}
\{v\in V(G_b):N_{G_b}(v)=\emptyset\}=\{v_i:\lambda<i\le n\},\qquad\text{where }
\lambda=\max\{j:b_j=1\},
\end{equation}
and $\iso(G_b)=n-\lambda$.

\begin{definition}\label{def:vicinal}
For a graph $G$, the vicinal preorder $\preceq_G$ on $V(G)$ is given by
$u\preceq_G w$ if and only if $N_G(u)\setminus\{w\}\subseteq N_G(w)\setminus\{u\}$.
\end{definition}

Threshold graphs can be described in several equivalent ways, and we use more than one of
these descriptions in the sequel. The following characterizations are classical.

\begin{theorem}[\cite{CH,CN1,Kl,MP,NR}]\label{thm:known}
For a finite simple graph $G$, the following are equivalent:
\begin{enumerate}
\item[(1)] $G$ is a threshold graph.
\item[(2)] $G$ has no induced subgraph isomorphic to $2K_2$, $C_4$ or $P_4$.
\item[(3)] The vicinal preorder $\preceq_G$ is total.
\item[(4)] $I(G)$ is squarefree strongly stable with respect to some linear order on $V(G)$.
\end{enumerate}
\end{theorem}

Here (1) $\Leftrightarrow$ (2) and (1) $\Leftrightarrow$ (3) are due to Chv\'atal and Hammer
\cite{CH}, see also~\cite[Theorem 1.2.4]{MP} and (1) $\Leftrightarrow$ (4) restates the fact that threshold
graphs and one-dimensional shifted complexes are the same objects, see~\cite{CN1,Kl},
\cite[Example 2.6]{NR}. To compute matching numbers of induced subgraphs of threshold graphs,
we study the bipartite graph formed by the edges between zero vertices and one vertices.
We also need the deficiency version of Hall's theorem, due to K\"onig
and Ore.

\begin{theorem}[{\cite[Chapter 1]{LP}}]\label{thm:hall}
Let $B$ be a bipartite graph with parts $X$ and $Y$. Then the maximum size of a matching of
$B$ is
\[
|X|-\max_{T\subseteq X}\bigl(|T|-|N_B(T)|\bigr),
\]
where $N_B(T)$ is the set of vertices adjacent to some vertex of $T$ and the maximum is taken
over all subsets $T$ of $X$, including $T=\emptyset$.
\end{theorem}

\section{Matchings of induced subgraphs of threshold graphs}\label{sec:suffix}

We now compute, from the binary string, the matching number of every induced subgraph of a
threshold graph.

Let $G=G_b$ be a threshold graph on $[n]$, where $b=b_1\cdots b_n$ with $b_1=0$. For
$A\subseteq[n]$, we set $A_0=A\cap Z$ and $A_1=A\cap O$.

\begin{lemma}\label{lem:induced}
Let $A=\{a_1<\cdots<a_m\}\subseteq[n]$ be nonempty. Then the map $a_t\mapsto t$ is an
isomorphism from $G[A]$ onto the threshold graph with binary string $c_1\cdots c_m$, where
$c_1=0$ and $c_t=b_{a_t}$ for $2\le t\le m$. Moreover, $A_0$ is an independent set of $G[A]$,
$A_1$ is a clique of $G[A]$ and
\begin{equation}\label{eq:induced-nbhd}
N_{G[A]}(x)=\{y\in A_1:y>x\}\quad\text{for all } x\in A_0.
\end{equation}
\end{lemma}

\begin{proof}
By Definition~\ref{def:threshold}, for $i<j$ we have $\{v_i,v_j\}\in E(G)$ if and only if
$b_j=1$. Let $1\le t<t'\le m$. Since $a_t<a_{t'}$, we get
$\{a_t,a_{t'}\}\in E(G[A])$ if and only if $b_{a_{t'}}=1$. Since $t'\ge2$, we have
$c_{t'}=b_{a_{t'}}$. Therefore, $\{a_t,a_{t'}\}\in E(G[A])$ if and only if $c_{t'}=1$, that is,
if and only if $\{t,t'\}$ is an edge of the threshold graph with binary string $c_1\cdots c_m$.

As $G[A]$ is induced, we have $N_{G[A]}(x)=N_G(x)\cap A$ for all
$x\in A$. If $x\in A_0$, then $x\in Z$ and by \eqref{eq:nbhd},
\[
N_{G[A]}(x)=\{t\in A:t>x,\ b_t=1\}=\{y\in A_1:y>x\}.
\]
In particular, no two elements of $A_0$ are adjacent, so $A_0$ is independent in $G[A]$. Finally, any two elements $y<y'$ of $A_1$ are adjacent, since $b_{y'}=1$ and hence
$A_1$ is a clique of $G[A]$.
\end{proof}

\begin{definition}\label{def:deficiency}
Let $A\subseteq[n]$. For $x\in[n+1]$, we set
\[
\delta_A(x)=|\{y\in A_0:y\ge x\}|-|\{y\in A_1:y\ge x\}|.
\]
The deficiency of $A$ is
\[
D(A)=\max\Bigl(0,\ \max_{x\in A_0}\delta_A(x)\Bigr),
\]
where $\max_{x\in A_0}\delta_A(x)=-\infty$ if $A_0=\emptyset$.
\end{definition}

Let $A\subseteq[n]$. If $x\in A_0$, then $x\notin A_1$ and hence
$\delta_A(x)=|\{y\in A_0:y\ge x\}|-|\{y\in A_1:y>x\}|$. Let $B_A$ denote the bipartite graph
with parts $A_0$ and $A_1$ in which $x\in A_0$ is adjacent to $y\in A_1$ exactly when
$x<y$. By \eqref{eq:induced-nbhd}, $B_A$ has the same edges as $G[A]$ between $A_0$ and $A_1$. We
write $m(A)$ for the matching number of $B_A$.

\begin{lemma}\label{lem:chain}
If $x,x'\in A_0$ with $x<x'$, then
$N_{B_A}(x')\subseteq N_{B_A}(x)$. In particular, $B_A$ is a chain graph and
$N_{B_A}(T)=N_{B_A}(\min T)$ for every nonempty subset $T$ of $A_0$.
\end{lemma}

\begin{proof}
By construction of $B_A$, $N_{B_A}(x)=\{y\in A_1:y>x\}$ for every $x\in A_0$. Let
$x,x'\in A_0$ with $x<x'$. If $y\in N_{B_A}(x')$, then $y>x'>x$ and hence $y\in N_{B_A}(x)$.
Therefore, $N_{B_A}(x')\subseteq N_{B_A}(x)$, i.e., $B_A$ is a chain graph. Now, let
$T\subseteq A_0$ be nonempty. Then $N_{B_A}(T)=\bigcup_{x\in T}N_{B_A}(x)$. Since
$N_{B_A}(x)\subseteq N_{B_A}(\min T)$ for all $x\in T$, we get $N_{B_A}(T)=N_{B_A}(\min T)$.
\end{proof}

\begin{lemma}\label{lem:hall}
For every $A\subseteq[n]$, the maximum size of a matching of $B_A$ is $m(A)=|A_0|-D(A)$.
\end{lemma}

\begin{proof}
Theorem~\ref{thm:hall} gives
\begin{equation}\label{eq:hall-max}
m(A)=|A_0|-\max_{T\subseteq A_0}\bigl(|T|-|N_{B_A}(T)|\bigr).
\end{equation}
The maximum in \eqref{eq:hall-max} is the deficiency of $B_A$ with respect to $A_0$ in the
sense of Ore~\cite[Section 1.3]{LP} and $T=\emptyset$ contributes $0$ to it. Let
$T\subseteq A_0$ be nonempty and set $x=\min T$. By Lemma~\ref{lem:chain},
$N_{B_A}(T)=\{y\in A_1:y>x\}$. Since every element of $T$ is at least $x$, we have
$T\subseteq\{y\in A_0:y\ge x\}$. Consequently,
\[
|T|-|N_{B_A}(T)|\le|\{y\in A_0:y\ge x\}|-|\{y\in A_1:y>x\}|=\delta_A(x),
\]
and equality holds for $T=\{y\in A_0:y\ge x\}$. Thus, the maximum in \eqref{eq:hall-max} equals
\[
\max\Bigl(0,\ \max_{x\in A_0}\delta_A(x)\Bigr)=D(A).
\]
\end{proof}

Since $A_1$ is a clique of $G[A]$, the one vertices of $A$ that are not matched into $A_0$ can
be matched among themselves. Together with Lemma~\ref{lem:hall}, this gives the matching number
of every induced subgraph of $G$.

\begin{theorem}\label{thm:matching-number}
Let $G=G_b$ be a threshold graph on $[n]$. Then for every $A\subseteq[n]$,
\[
\nu\bigl(G[A]\bigr)=\Bigl\lfloor\frac{|A_1|+m(A)}{2}\Bigr\rfloor
=\Bigl\lfloor\frac{|A|-D(A)}{2}\Bigr\rfloor .
\]
\end{theorem}

\begin{proof}
Lemma~\ref{lem:hall} gives $|A_1|+m(A)=|A_1|+|A_0|-D(A)=|A|-D(A)$. Therefore, it is
enough to prove the first equality.

We first prove that $\nu(G[A])\ge\lfloor(|A_1|+m(A))/2\rfloor$. Let $M_0$ be a matching of
$B_A$ with $|M_0|=m(A)$ and let $R\subseteq A_1$ consist of the vertices of $A_1$ not covered by
$M_0$. Then $|R|=|A_1|-m(A)$. By Lemma~\ref{lem:induced}, $A_1$ is a clique of $G[A]$ and hence
$G[R]$ has a matching $M_1$ with $|M_1|=\lfloor(|A_1|-m(A))/2\rfloor$. Since no vertex of $R$ is
covered by $M_0$, the set $M_0\cup M_1$ is a matching of $G[A]$. Therefore,
\[
\nu(G[A])\ge m(A)+\Bigl\lfloor\frac{|A_1|-m(A)}{2}\Bigr\rfloor
=\Bigl\lfloor\frac{|A_1|+m(A)}{2}\Bigr\rfloor.
\]

To bound $\nu(G[A])$ from above, take any matching $M$ of $G[A]$. Since $A_0$ is independent in
$G[A]$ by Lemma~\ref{lem:induced}, each edge of $M$ meets $A_1$. Let $M'\subseteq M$ consist of
the edges having one endpoint in $A_0$ and one in $A_1$ and set $M''=M\setminus M'$. Then $M'$ is a matching of $B_A$ and hence
$|M'|\le m(A)$. Moreover, the edges of $M''$ are contained in $A_1\setminus V(M')$, a set with
$|A_1|-|M'|$ elements. Thus,
$|M''|\le\lfloor(|A_1|-|M'|)/2\rfloor$. It follows that
\[
|M|=|M'|+|M''|\le\Bigl\lfloor\frac{|A_1|+|M'|}{2}\Bigr\rfloor
\le\Bigl\lfloor\frac{|A_1|+m(A)}{2}\Bigr\rfloor,
\]
where the last inequality follows from $|M'|\le m(A)$.
\end{proof}

As a consequence of Theorem~\ref{thm:matching-number}, we obtain the following description of
the matchable subsets of $[n]$.

\begin{corollary}\label{cor:matchable}
Let $G=G_b$ be a threshold graph on $[n]$. Then $A\subseteq[n]$ is matchable if and only if
$|A|$ is even and
\begin{equation}\label{eq:ballot}
\bigl|\{y\in A_0:y\ge x\}\bigr|\le\bigl|\{y\in A_1:y>x\}\bigr|\quad\text{for all } x\in A_0.
\end{equation}
\end{corollary}

\begin{proof}
Note that $A$ is matchable if and only if $|A|$ is even and $\nu(G[A])=|A|/2$. Assume that
$|A|$ is even. Then, by Theorem~\ref{thm:matching-number}, $\nu(G[A])=|A|/2$ if and only if
$\lfloor(|A|-D(A))/2\rfloor=|A|/2$. Since $D(A)$ is a non-negative integer, this holds if and
only if $D(A)=0$, that is, $\delta_A(x)\le0$ for all $x\in A_0$, which is precisely
\eqref{eq:ballot}.
\end{proof}

Reading the elements of $A$ in decreasing order and recording $+1$ for each element of $A_1$
and $-1$ for each element of $A_0$, condition \eqref{eq:ballot} says that all the partial sums
are non-negative, which is a ballot condition. Taking $A=[n]$ in
Theorem~\ref{thm:matching-number}, we obtain the matching number of $G_b$ itself.

\begin{corollary}\label{cor:nu}
Let $G_b$ be a threshold graph on $[n]$. Then
\[
\nu(G_b)=\Bigl\lfloor\frac{n-D([n])}{2}\Bigr\rfloor,\qquad\text{where}\quad
D([n])=\max_{1\le x\le n+1}\delta_{[n]}(x)
\]
is the largest excess of zeros over ones in a terminal segment $b_x\cdots b_n$ of $b$, the
empty segment included.
\end{corollary}

\begin{proof}
The first equality is Theorem~\ref{thm:matching-number} with $A=[n]$ and it can also be
derived recursively from the join formula~\cite[Theorem 3.1]{WS}. Let $x\in[n]$ with
$b_x=1$. The sets $\{y\in[n]:y\ge x\}$ and $\{y\in[n]:y\ge x+1\}$ have the same zero vertices,
and the first one has exactly one more one vertex. Therefore,
$\delta_{[n]}(x)<\delta_{[n]}(x+1)$. So the maximum of $\delta_{[n]}$ over
$[n+1]$ is attained either at $x=n+1$ or at a zero vertex. Since $\delta_{[n]}(n+1)=0$, this
maximum equals $\max(0,\max_{x\in Z}\delta_{[n]}(x))=D([n])$.
\end{proof}

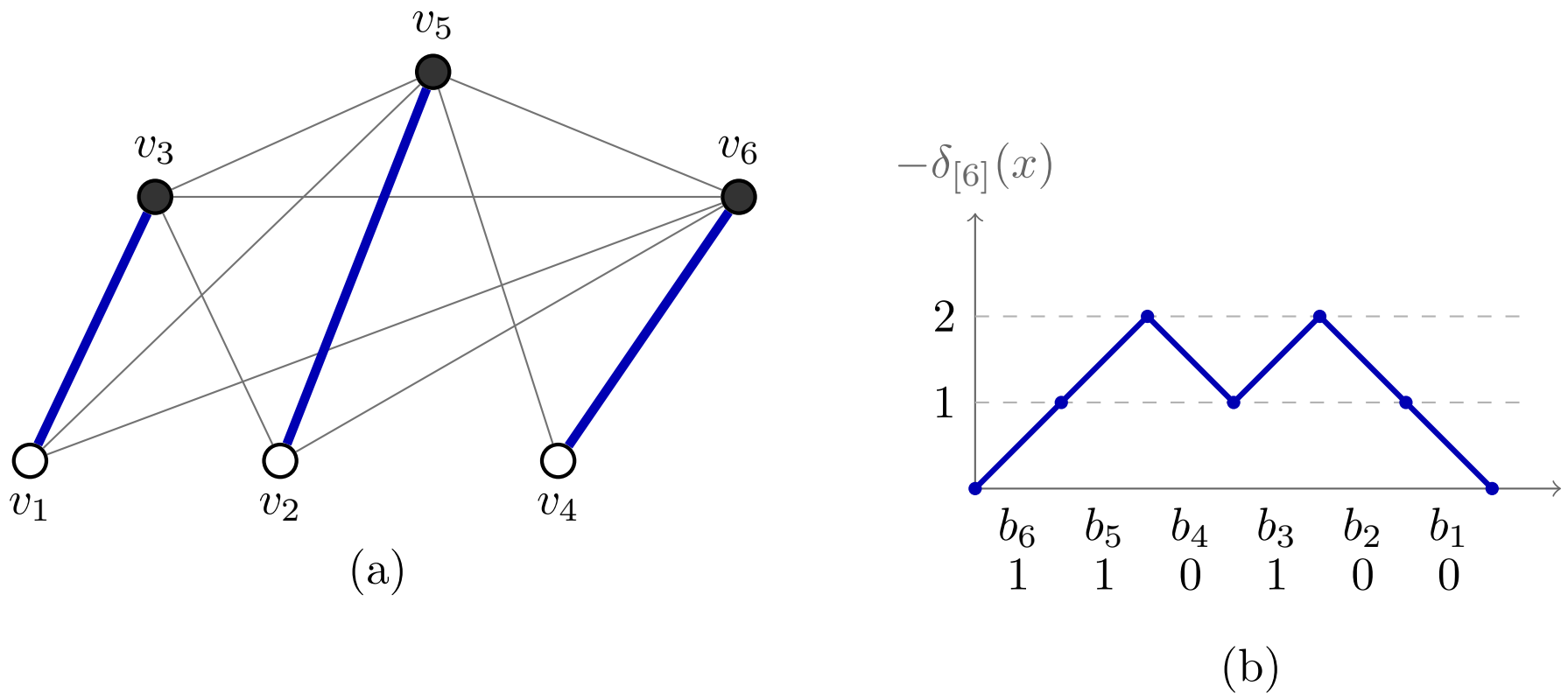
\begin{figure}[ht]
\centering
\begin{tikzpicture}[scale=1.05]
\node[zero] (v1) at (0.8,0) {}; \node[zero] (v2) at (2.6,0) {}; \node[zero] (v4) at (4.6,0) {};
\node[one] (v3) at (1.7,1.9) {}; \node[one] (v5) at (3.7,2.8) {}; \node[one] (v6) at (5.9,1.9) {};
\foreach \a/\c in {v1/v5,v1/v6,v2/v3,v2/v6,v3/v5,v4/v5,v3/v6,v5/v6}
  \draw[edge] (\a)--(\c);
\draw[medge] (v1)--(v3); \draw[medge] (v2)--(v5); \draw[medge] (v4)--(v6);
\foreach \v/\i in {v1/1,v2/2,v4/4} \node[lab,below=3pt] at (\v) {$v_{\i}$};
\foreach \v/\i in {v3/3,v5/5,v6/6} \node[lab,above=3pt] at (\v) {$v_{\i}$};
\node[lab] at (3.3,-0.8) {(a)};
\begin{scope}[xshift=7.6cm,yshift=-0.2cm,scale=0.62]
\draw[->,black!60] (0,0)--(6.8,0);
\draw[->,black!60] (0,0)--(0,3.2) node[above,lab] {$-\delta_{[6]}(x)$};
\foreach \y in {1,2} \draw[black!30,dashed] (0,\y)--(6.4,\y);
\foreach \y in {1,2} \node[lab,left] at (0,\y) {$\y$};
\draw[very thick,blue!70!black] (0,0)--(1,1)--(2,2)--(3,1)--(4,2)--(5,1)--(6,0);
\foreach \x/\y in {0/0,1/1,2/2,3/1,4/2,5/1,6/0} \fill[blue!70!black] (\x,\y) circle (2.2pt);
\foreach \x/\l in {0.5/b_6,1.5/b_5,2.5/b_4,3.5/b_3,4.5/b_2,5.5/b_1}
  \node[lab,below] at (\x,0) {$\l$};
\foreach \x/\l in {0.5/1,1.5/1,2.5/0,3.5/1,4.5/0,5.5/0}
  \node[lab,below] at (\x,-0.6) {$\l$};
\node[lab] at (3.2,-2.1) {(b)};
\end{scope}
\end{tikzpicture}
\caption{(a) The threshold graph $G_b$ with $b=001011$. The white vertices are zero vertices,
the black vertices are one vertices and the thick edges form a perfect matching. (b) The values
$-\delta_{[6]}(x)$ for $x=7,6,\dots,1$.}
\label{fig:running}
\end{figure}

We illustrate the above results with an example. Let $b=001011$. Then $Z=\{1,2,4\}$,
$O=\{3,5,6\}$ and $G_b$ is the graph shown in Figure~\ref{fig:running}(a). The values of
$\delta_{[6]}(x)$ for $x=7,6,\dots,1$ are $0,-1,-2,-1,-2,-1,0$ (see
Figure~\ref{fig:running}(b)). Hence $D([6])=0$ and $\nu(G_b)=3$. The set $A=\{1,2,4,5\}$ is
not matchable, since at $x=1$ the two sides of \eqref{eq:ballot} are $3$ and $1$.
In this case, $\delta_A(1)=2$, $\delta_A(2)=1$ and $\delta_A(4)=0$, so $D(A)=2$ and
$\nu(G[A])=1$. On the other hand, the set $A'=\{1,2,3,5\}$ satisfies \eqref{eq:ballot} and
$\{\{1,3\},\{2,5\}\}$ is a perfect matching of $G[A']$.

\section{Squarefree powers of squarefree strongly stable ideals}\label{sec:stable}

Throughout this section, $<$ is a linear order on $[n]$ and $I\subset S$ denotes a nonzero
squarefree monomial ideal which is squarefree strongly stable for $<$ and has all its generators
in degree $d$. Put $\mathcal F=\{\supp u:u\in G(I)\}$ and for $k\ge1$ let $\mathcal F_k$
consist of the sets
$F_1\sqcup\cdots\sqcup F_k$ with $F_1,\dots,F_k\in\mathcal F$ pairwise disjoint. By
\eqref{eq:gens-general}, $G(I^{[k]})=\{x^A:A\in\mathcal F_k\}$, so $\nu(I)$ is the largest $k$
with $\mathcal F_k\neq\emptyset$. For $1\le k\le\nu(I)$, we set
$\rho_{\min}(k)=\min\{\rho(A):A\in\mathcal F_k\}$.

Our first result shows that squarefree strong stability passes from $I$ to all its nonzero
squarefree powers, with respect to the same linear order. This allows us to apply
Lemma~\ref{lem:AHH} to each $I^{[k]}$.

\begin{theorem}\label{thm:shifted}
For every $1\le k\le\nu(I)$, the ideal $I^{[k]}$ is squarefree strongly stable with respect to
$<$.
\end{theorem}

\begin{proof}
Let $A=F_1\sqcup\cdots\sqcup F_k\in\mathcal F_k$, $q\in A$ and $p\in[n]\setminus A$ with $q<p$.
Without loss of generality, we may assume that $q\in F_1$. Set
$F_1'=(F_1\setminus\{q\})\cup\{p\}$. Since $p\notin F_1$ and $\mathcal F$ is shifted with
respect to $<$, we have $F_1'\in\mathcal F$. On the other hand, since $p\notin A$, we have
$F_1'\cap F_j=\emptyset$ for all $2\le j\le k$. Consequently,
\[
(A\setminus\{q\})\cup\{p\}=F_1'\sqcup F_2\sqcup\cdots\sqcup F_k\in\mathcal F_k,
\]
and hence $\mathcal F_k$ is shifted with respect to $<$.
\end{proof}

By~\cite[Proposition 2.2]{Fic}, the v-number of a monomial ideal is at least its initial degree
minus one. We show that $I$ and all its nonzero squarefree powers attain this lower bound, and
we give an explicit colon ideal which realizes it.

\begin{theorem}\label{thm:vnumber}
Let $a_1<\cdots<a_n$ be the elements of $[n]$ listed with respect to $<$ and set
\[
A=\{a_{n-d+2},a_{n-d+3},\dots,a_n\}\quad\text{and}\quad
T=\{p\in[n]\setminus A:A\cup\{p\}\in\mathcal F\},
\]
with $A=\emptyset$ if $d=1$. Then $(I:x^{A})=(x_p:p\in T)$ is a prime ideal and
$\vnum(I)=d-1$. In particular, $\vnum(I^{[k]})=kd-1$ for all $1\le k\le\nu(I)$.
\end{theorem}

\begin{proof}
Suppose first that $d=1$. Then $A=\emptyset$, the ideal $I$ is generated by variables and
$(I:1)=I=(x_p:p\in T)$ is prime. So $\vnum(I)=0=d-1$. Now let $d\ge2$. By
\cite[Proposition 2.2]{Fic}, $\vnum_{\mathfrak p}(J)\ge\alpha(J)-1$ for every monomial ideal
$J\subset S$ and every $\mathfrak p\in\Ass(S/J)$. As $I$ is monomial and
$\alpha(I)=d$, we get $\vnum(I)\ge d-1$. So it remains to prove
that $(I:x^{A})=(x_p:p\in T)$ and $T\neq\emptyset$. Indeed, in this case
$(I:x^{A})$ is a prime ideal. Since $\deg x^{A}=d-1<d$, we have $x^{A}\notin I$ and hence
$(I:x^{A})\in\Ass(S/I)$. Consequently, $\vnum(I)\le\deg x^{A}=d-1$.

Note that $(I:x^{A})$ is generated by the monomials $x^{B\setminus A}$ with $B\in\mathcal F$.
Since $|B|=d>|A|$, we have $B\setminus A\neq\emptyset$ for all such $B$. Next we prove that
$A\cup\{q\}\in\mathcal F$, that is, $q\in T$, whenever $B\in\mathcal F$ and $q\in B\setminus A$.

Since $q\notin A$, we have $B\cap A\subseteq B\setminus\{q\}$ and hence
$e(B):=d-1-|B\cap A|\ge0$. We proceed by induction on $e(B)$. If $e(B)=0$, then
$|B\cap A|=d-1=|A|$, so that $A\subseteq B\setminus\{q\}$. Since $|B\setminus\{q\}|=d-1=|A|$, we
get $B\setminus\{q\}=A$ and hence $A\cup\{q\}=B\in\mathcal F$. Now, let $e(B)>0$. Then
$|B\cap A|<|A|$, so we may choose $a\in A\setminus B$. Moreover, $B\setminus\{q\}\neq A$ and
since both sets have $d-1$ elements, we may choose $c\in(B\setminus\{q\})\setminus A$. Since $A$
consists of the $d-1$ largest elements of $[n]$ and $c\notin A$, we have $c<a$. As $c\in B$ and
$a\notin B$, the shiftedness of $\mathcal F$ gives $B'=(B\setminus\{c\})\cup\{a\}\in\mathcal F$.
Since $c\neq q$, the element $q$ is not removed and hence $q\in B'\setminus A$. Moreover,
$a\in A$ and $c\notin A$ and hence $|B'\cap A|=|B\cap A|+1$, that is, $e(B')=e(B)-1$. Applying
induction to $B'$ gives $A\cup\{q\}\in\mathcal F$.

Consequently, every generator $x^{B\setminus A}$ of $(I:x^{A})$ is divisible by $x_q$ for some
$q\in T$ and hence $(I:x^{A})\subseteq(x_p:p\in T)$. Conversely, if $q\in T$, then
$x_q=x^{B\setminus A}$ with $B=A\cup\{q\}\in\mathcal F$ and thus $x_q\in(I:x^{A})$. Therefore,
$(I:x^{A})=(x_p:p\in T)$. Since $I\neq0$, we may choose $B\in\mathcal F$ and
$q\in B\setminus A$ and then $q\in T$ by what we have just shown. Hence $T\neq\emptyset$.
Finally, for $1\le k\le\nu(I)$, Theorem~\ref{thm:shifted} tells us that $I^{[k]}\neq0$ is
squarefree strongly stable with all generators of degree $kd$. Applying the above to $I^{[k]}$, we obtain
$\vnum(I^{[k]})=kd-1$.
\end{proof}

Next we compute the graded Betti numbers and the depth of the squarefree powers of $I$. The depth
formula also determines the behaviour of the normalized depth function of $I$.

\begin{theorem}\label{thm:homology}
Let $1\le k\le\nu(I)$. Then $I^{[k]}$ has a $kd$-linear resolution,
\[
\begin{gathered}
\beta_{i,i+kd}\bigl(I^{[k]}\bigr)=\sum_{A\in\mathcal F_k}\binom{n+1-\rho(A)-kd}{i}
\quad\text{for all } i\ge0,\\
\depth\bigl(S/I^{[k]}\bigr)=kd-2+\rho_{\min}(k),
\end{gathered}
\]
and $g_I(k)=\rho_{\min}(k)-1$. Moreover, $g_I$ is a non-decreasing function.
\end{theorem}

\begin{proof}
Theorem~\ref{thm:shifted} shows that $I^{[k]}\neq0$ is squarefree strongly stable with all
generators of degree $kd$ and $\{\supp u:u\in G(I^{[k]})\}=\mathcal F_k$. Applying Lemma~\ref{lem:AHH} to $I^{[k]}$, with $d$ replaced by $kd$, we
obtain the $kd$-linear resolution of $I^{[k]}$ and the formula for $\beta_{i,i+kd}(I^{[k]})$.
Moreover, $\rho_{\min}(k)$ is the least value of $\rho$ on the supports of the generators of
$I^{[k]}$, so \eqref{eq:pd} gives $\pd(I^{[k]})=n+1-kd-\rho_{\min}(k)$. Using
$\pd(S/I^{[k]})=\pd(I^{[k]})+1$ and the Auslander--Buchsbaum formula, we get
\[
\depth\bigl(S/I^{[k]}\bigr)=n-\pd\bigl(I^{[k]}\bigr)-1=kd-2+\rho_{\min}(k).
\]
Since $d_k=kd$, this gives
$g_I(k)=\depth(S/I^{[k]})-(kd-1)=\rho_{\min}(k)-1$.

It follows that $g_I$ is non-decreasing exactly when $\rho_{\min}(k-1)\le\rho_{\min}(k)$ for
$2\le k\le\nu(I)$. Let $A=F_1\sqcup\cdots\sqcup F_k\in\mathcal F_k$ with
$\rho(A)=\rho_{\min}(k)$ and let $a$ be the smallest element of $A$ with respect to $<$. Then
$a\in F_j$ for exactly one $j$. Since $k\ge2$, there exists $i\neq j$. Set $A'=A\setminus F_i$.
Then $A'$ is the union of the $k-1$ pairwise disjoint sets $F_l$ with $l\neq i$, so
$A'\in\mathcal F_{k-1}$. Moreover, $a\in A'\subseteq A$, so $a$ is also the smallest element of
$A'$ and hence $\rho(A')=\rho(A)$. Therefore,
\[
\rho_{\min}(k-1)\le\rho(A')=\rho(A)=\rho_{\min}(k),
\]
that is, $g_I(k-1)\le g_I(k)$.
\end{proof}

We now turn to the Cohen-Macaulay property of the squarefree powers of $I$. Since the depth of
$S/I^{[k]}$ is known, $S/I^{[k]}$ is Cohen-Macaulay exactly when its
dimension satisfies an upper bound, which can be expressed in terms of $\mathcal F$ as follows.

\begin{theorem}\label{thm:CMcrit}
Let $1\le k\le\nu(I)$ and set $\theta_k=kd-2+\rho_{\min}(k)$. Then
$\theta_k\le\dim S/I^{[k]}$ and the following are equivalent:
\begin{enumerate}
\item[(a)] $S/I^{[k]}$ is Cohen-Macaulay.
\item[(b)] Every subset of $[n]$ with $\theta_k+1$ elements contains $k$ pairwise disjoint
members of $\mathcal F$.
\item[(c)] Every subset of $[n]$ which meets all members of $\mathcal F_k$ has at least
$n-\theta_k$ elements.
\end{enumerate}
\end{theorem}
\begin{proof}
Let $\Delta_k$ be the family of subsets of $[n]$ which contain no member of $\mathcal F_k$.
Since $G(I^{[k]})=\{x^A:A\in\mathcal F_k\}$, a squarefree monomial $x^W$ lies in $I^{[k]}$ if
and only if $W$ contains a member of $\mathcal F_k$. Hence $\Delta_k$ is closed under taking
subsets, it consists of the sets $W$ with $x^W\notin I^{[k]}$ and
$\dim S/I^{[k]}=\max\{|W|:W\in\Delta_k\}$. By Theorem~\ref{thm:homology},
$\depth(S/I^{[k]})=\theta_k$.

Let $a_1<\cdots<a_n$ be the elements of $[n]$ listed with respect to $<$. Choose
$A\in\mathcal F_k$ with $\rho(A)=\rho_{\min}(k)$. All the $kd$ elements of $A$ have position
at least $\rho_{\min}(k)$ and hence $n\ge\rho_{\min}(k)+kd-1=\theta_k+1$. In particular, the set
$W_0=\{a_1,\dots,a_{\theta_k}\}$ is defined. If $B\in\mathcal F_k$, then every element of $B$ has
position at least $\rho(B)\ge\rho_{\min}(k)$ and hence
$B\cap W_0\subseteq\{a_{\rho_{\min}(k)},\dots,a_{\theta_k}\}$, a set with $kd-1$ elements. Since
$|B|=kd$, the set $B$ is not contained in $W_0$. Therefore, $W_0\in\Delta_k$ and
$\theta_k\le\dim S/I^{[k]}$.

Since $\depth(S/I^{[k]})=\theta_k\le\dim S/I^{[k]}$, the ring $S/I^{[k]}$ is Cohen-Macaulay if
and only if $\dim S/I^{[k]}\le\theta_k$, that is, if and only if no member of $\Delta_k$ has more
than $\theta_k$ elements.

We prove (a)$\Leftrightarrow$(b). Since $\Delta_k$ is closed under taking subsets, no member of
$\Delta_k$ has more than $\theta_k$ elements if and only if no subset of $[n]$ with $\theta_k+1$
elements belongs to $\Delta_k$, that is, every such subset contains a member of $\mathcal F_k$.
Finally, a set contains a member of $\mathcal F_k$ if and only if it contains $k$ pairwise
disjoint members of $\mathcal F$.

Now, we prove (a)$\Leftrightarrow$(c). A set $T\subseteq[n]$ meets all members of $\mathcal F_k$ if
and only if $[n]\setminus T\in\Delta_k$. Hence the smallest cardinality of such a set $T$ is
$n-\dim S/I^{[k]}$ and (c) holds if and only if $\dim S/I^{[k]}\le\theta_k$.
\end{proof}
Theorem~\ref{thm:homology} shows that $g_I$ is non-increasing, as
Conjecture~\ref{conj:EHHS} predicts, if and only if $g_I$ is constant. This is the case if
$d\le2$. Indeed, if $d=1$, then $\mathcal F=\{\{p\}:p\in P\}$ for a set $P\subseteq[n]$ which is
shifted with respect to $<$ and $\mathcal F_k$ consists of all $k$-subsets of $P$. Hence
$\rho_{\min}(k)$ is the position of the smallest element of $P$ for every $1\le k\le|P|=\nu(I)$,
and $g_I$ is constant. If $d=2$, then $\mathcal F$ is the edge set of a graph $G$ on $[n]$ and
$I=I(G)$ is squarefree strongly stable with respect to $<$, so $G$ is a
threshold graph by Theorem~\ref{thm:known} and $g_I$ is constant by Corollary~\ref{cor:depth}.

For $d=3$ this is no longer true. Let $n=7$ with the natural order on $[7]$ and let $I\subset S$
be the ideal with generators $x^F$, where
\[
F\in\mathcal F=\bigl\{\{1,6,7\}\bigr\}\cup\bigl\{F\subseteq[2,7]:|F|=3,\ F\cap\{6,7\}\neq
\emptyset\bigr\}.
\]
We verify that $\mathcal F$ is shifted. Let $F\in\mathcal F$, $q\in F$ and $p\in[7]\setminus F$
with $q<p$ and set $F'=(F\setminus\{q\})\cup\{p\}$. If $F=\{1,6,7\}$, then $q=1$ and
$2\le p\le5$, since $6$ and $7$ cannot be replaced and hence $F'=\{p,6,7\}\in\mathcal F$. If
$F\subseteq[2,7]$, then $F'\subseteq[2,7]$. In this case, if $q\notin\{6,7\}$, then
$F'\supseteq F\cap\{6,7\}\neq\emptyset$ and if $q=6$, then $p=7\in F'$. The case $q=7$ does not
occur. Therefore, $\mathcal F$ is shifted. The sets $\{2,3,6\}$ and $\{4,5,7\}$ are disjoint
members of $\mathcal F$, while three pairwise disjoint members would need nine elements. Hence
$\nu(I)=2$. The only member of $\mathcal F$ containing $1$ is $\{1,6,7\}$ and every member of
$\mathcal F$ meets $\{6,7\}$. Therefore, $\mathcal F_2=\{[2,7]\}$ and hence $\rho_{\min}(1)=1$
and $\rho_{\min}(2)=2$. It follows from Theorem~\ref{thm:homology} that
\[
g_I(1)=0<1=g_I(2).
\]
As in the example of Seyed Fakhari~\cite{Fakhari1}, the second squarefree power is principal.

The number of variables in this example is the smallest possible. Indeed, suppose that $g_I$ is
not constant. Then $d\ge3$ and $\nu(I)\ge2$, so that $n\ge2d$. If
$d\ge4$, then $n\ge8$. Let $d=3$ and assume that $n\le6$. Then $n=6$ and every member of
$\mathcal F_2$ has six elements, so $\mathcal F_2=\{[6]\}$ and $\nu(I)=2$. Hence
$\rho_{\min}(2)=1$ and since $\rho_{\min}(1)\ge1$, Theorem~\ref{thm:homology} gives
$g_I(1)\ge g_I(2)=0$. As $g_I$ is non-decreasing, $g_I(1)=g_I(2)$, a contradiction. Therefore,
$n\ge7$.

\section{Threshold graphs}\label{sec:threshold}

The results of Section~\ref{sec:stable} are now applied to edge ideals of threshold graphs.
Without loss of generality, every threshold graph considered here is of the form $G=G_b$. Its vicinal preorder is total by Theorem~\ref{thm:known}.
The next lemma gives an explicit linear extension of it in terms of the binary string.

\begin{lemma}\label{lem:vicinal-order}
Let $G=G_b$ with $Z=\{z_1<\cdots<z_s\}$ and $O=\{w_1<\cdots<w_\ell\}$. Define the vicinal
order $u_1<\cdots<u_n$ on $V(G)$ by
\[
u_r=z_{s+1-r}\ (1\le r\le s),\qquad u_{s+j}=w_j\ (1\le j\le\ell),
\]
that is, the zero vertices in decreasing order of index followed by the one vertices in
increasing order of index. Then $u_r\preceq_G u_{r'}$ for all $r\le r'$. In particular, the
vicinal order is a linear extension of $\preceq_G$.
\end{lemma}

\begin{proof}
Since $\preceq_G$ is reflexive, it suffices to consider $1\le r<r'\le n$. Set $u=u_r$ and
$u'=u_{r'}$. Since no vertex of $N(u)\setminus\{u'\}$ equals $u$ or $u'$, we only have
to check that $N(u)\setminus\{u'\}\subseteq N(u')$. By the construction of the vicinal
order, if $u$ is a one vertex, then so is $u'$. So four cases can occur.

Case 1. Suppose $u=v_i$ and $u'=v_{i'}$ with $i,i'\in Z$. Then $i>i'$ and hence
$N(u)=\{v_t:t>i,\ b_t=1\}\subseteq\{v_t:t>i',\ b_t=1\}=N(u')$.

Case 2. Suppose $u=v_i$ with $i\in Z$ and $u'=v_j$ with $j\in O$ and $i<j$. Let
$v_t\in N(u)\setminus\{u'\}$. Then $t>i$, $b_t=1$ and $t\neq j$. If $t<j$, then
$v_t\in N(v_j)$, since $b_j=1$. If $t>j$, then $v_t\in N(v_j)$, since $b_t=1$.

Case 3. Suppose $u=v_i$ with $i\in Z$ and $u'=v_j$ with $j\in O$ and $j<i$. Let $v_t\in N(u)$.
Then $t>i>j$ and $b_t=1$ and hence $v_t\in N(v_j)$.

Case 4. Suppose $u=v_j$ and $u'=v_{j'}$ with $j,j'\in O$. Then $j<j'$. Let
$v_t\in N(v_j)\setminus\{v_{j'}\}$. Then $t\notin\{j,j'\}$ and either $t<j$ or $b_t=1$. If
$t<j'$, then $v_t\in N(v_{j'})$, since $b_{j'}=1$. If $t>j'$, then $t>j$. This implies that
$b_t=1$ and hence $v_t\in N(v_{j'})$.

Consequently, $u_r\preceq_G u_{r'}$ for all $r\le r'$. Now, assume that $u_r\preceq_G u_{r'}$
and $u_{r'}\not\preceq_G u_r$. If $r'\le r$, then by what we have proved, $u_{r'}\preceq_G u_r$,
which is a contradiction. Therefore, $r<r'$ and the vicinal order is a linear extension of
$\preceq_G$.
\end{proof}

\begin{figure}[ht]
\centering
\begin{tikzpicture}[xscale=1.35]
\foreach \r/\v/\t in {1/4/zero,2/2/zero,3/1/zero,4/3/one,5/5/one,6/6/one}{
  \node[\t] (u\r) at (\r,0) {};
  \node[lab,below=3pt] at (\r,0) {$v_{\v}$};
  \node[lab,below=14pt,black!60] at (\r,0) {$u_{\r}$};
}
\foreach \a/\c in {1/5,1/6,2/4,2/5,2/6,3/4,3/5,3/6,4/5,4/6,5/6}{
  \pgfmathsetmacro{\h}{0.42*(\c-\a)}
  \draw[black!60,thick] (u\a) .. controls (\a,\h) and (\c,\h) .. (u\c);
}
\end{tikzpicture}
\caption{The graph $G_b$ with $b=001011$ drawn along its vicinal order $u_1<\cdots<u_6$. White
vertices are zero vertices and black vertices are one vertices.}
\label{fig:arc}
\end{figure}
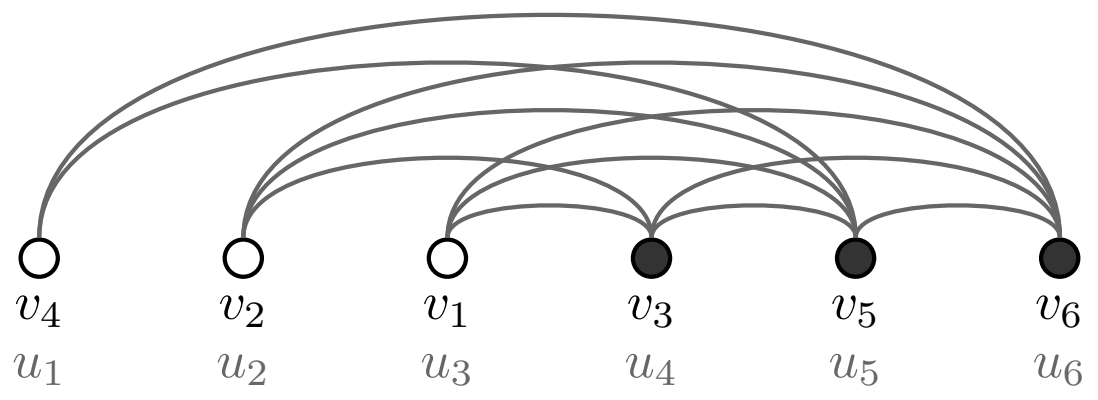

We set $\rk(u_r)=r$ for $1\le r\le n$. Then, for $\emptyset\neq A\subseteq V(G)$, the function
$\rho$ defined before Lemma~\ref{lem:AHH}, taken with respect to the vicinal order, is
$\rho(A)=\min\{\rk(a):a\in A\}$. For example, if $b=001011$, then the vicinal order is
$v_4<v_2<v_1<v_3<v_5<v_6$, see Figure~\ref{fig:arc}.

The next theorem shows that a linear extension of the vicinal preorder makes every nonzero
squarefree power of $I(G)$ squarefree strongly stable. In this way, the results of
Section~\ref{sec:stable} apply to threshold graphs.

\begin{theorem}\label{thm:threshold-shifted}
Let $G$ be a threshold graph and let $<$ be a linear extension of $\preceq_G$. Then for every
$1\le k\le\nu(G)$, the ideal $I(G)^{[k]}$ is squarefree strongly stable with respect to $<$.
\end{theorem}
\begin{proof}
When $E(G)=\emptyset$, we have $\nu(G)=0$ and the statement is empty. So let $G$ have an edge.
By Theorem~\ref{thm:shifted}, applied with $I=I(G)$ and $d=2$, it is enough to prove that
$E(G)$ is shifted with respect to $<$. Let $\{q,w\}\in E(G)$ and $p\in V(G)\setminus\{q,w\}$
with $q<p$. We first show that $q\preceq_G p$. By Theorem~\ref{thm:known}, $\preceq_G$ is total,
and hence $q\preceq_G p$ or $p\preceq_G q$. If $p\preceq_G q$ held without $q\preceq_G p$, then,
since $<$ is a linear extension of $\preceq_G$, we would get $p<q$, contradicting $q<p$.
Therefore, $q\preceq_G p$ and hence
\[
w\in N_G(q)\setminus\{p\}\subseteq N_G(p)\setminus\{q\}.
\]
Thus, $(\{q,w\}\setminus\{q\})\cup\{p\}=\{p,w\}\in E(G)$, as required.
\end{proof}

The converse of Theorem~\ref{thm:threshold-shifted} fails if the case $k=1$ is omitted. For example,
$I(C_4)^{[2]}=(x_1x_2x_3x_4)$ is squarefree strongly stable with respect to every linear order,
although $C_4$ is not a threshold graph.

From now on in this section, $u_1<\cdots<u_n$ is the vicinal order of $G=G_b$ and
$1\le k\le\nu(G)$. Note that $G$ then has an edge. For $1\le r\le n$, we set
\begin{equation}\label{eq:mkr}
m_k(r)=\bigl|\{A\in\Mk_k(G):\rho(A)=r\}\bigr|.
\end{equation}
Since every $A\in\Mk_k(G)$ has $2k$ elements of rank at least $\rho(A)$, we have $m_k(r)=0$
for $r>n-2k+1$. As a consequence of Theorem~\ref{thm:threshold-shifted} and
Lemma~\ref{lem:AHH}, the graded Betti numbers of $I(G)^{[k]}$ are given in terms of these
numbers as follows.

\begin{corollary}\label{cor:betti}
The ideal $I(G)^{[k]}$ has a $2k$-linear resolution and
\begin{align*}
\beta_{i,i+2k}\bigl(I(G)^{[k]}\bigr)&=\sum_{A\in\Mk_k(G)}\binom{n-\rho(A)-2k+1}{i}\\
&=\sum_{r=1}^{n-2k+1}m_k(r)\binom{n-r-2k+1}{i}\quad\text{for all } i\ge0.
\end{align*}
In particular, $\reg(I(G)^{[k]})=2k$ and these Betti numbers do not depend on $\KK$.
\end{corollary}

\begin{proof}
By Theorem~\ref{thm:threshold-shifted}, the vicinal order makes $I(G)^{[k]}$ squarefree
strongly stable and its minimal generators are the monomials $x^A$ with $A\in\Mk_k(G)$.
Applying Lemma~\ref{lem:AHH} with $d=2k$, we obtain the $2k$-linear resolution of $I(G)^{[k]}$
and the first formula. The second formula follows by grouping the sets $A$ according to the
value of $\rho(A)$. A $2k$-linear resolution gives $\reg(I(G)^{[k]})=2k$. Finally, the formula
involves only $n$, $k$ and the sets in $\Mk_k(G)$, so the Betti numbers are independent of $\KK$.
\end{proof}

Since the complement of a threshold graph is chordal, the linear resolution of $I(G)^{[k]}$ and
therefore $\reg(I(G)^{[k]})=2k$, can also be obtained from~\cite[Corollary 3.2]{EHHS2}.

\begin{lemma}\label{lem:rho-min}
Let $G$ be a threshold graph and let $1\le k\le\nu(G)$. Then the isolated vertices of $G$ are
$u_1,\dots,u_{\iso(G)}$ and $\min\{\rho(A):A\in\Mk_k(G)\}=\iso(G)+1$.
\end{lemma}

\begin{proof}
By \eqref{eq:isolated}, the $\iso(G)$ zero vertices of largest index are exactly the isolated
vertices of $G$. By the definition of the vicinal order, the zero vertices are
$u_1,\dots,u_s$, arranged in decreasing order of index. So $u_1,\dots,u_{\iso(G)}$ are the isolated
vertices of $G$. Since a matchable set contains no isolated vertex, every
$A\in\Mk_k(G)$ is contained in $\{u_{\iso(G)+1},\dots,u_n\}$ and hence
$\rho(A)\ge\iso(G)+1$.

To prove the reverse inequality, note that $\iso(G)<n$, since $G$ has an edge. Set
$u=u_{\iso(G)+1}$. By the first part, $u$ is not isolated. Choose a matching $N$ of $G$ with $|N|=\nu(G)$.
If $N$ does not cover $u$, choose $w\in N_G(u)$. By the maximality of $N$, the vertex $w$ is
covered by an edge $\{w,y\}\in N$ with $y\neq u$ and replacing $\{w,y\}$ by $\{u,w\}$ gives a
maximum matching which covers $u$. So we can take $N$ to cover $u$. Since
$|N|=\nu(G)\ge k$, we can choose $k$ edges of $N$, including the edge containing $u$. These $k$ edges
cover a set $A$ of $2k$ vertices. Then $A\in\Mk_k(G)$ and $u\in A$ and hence
$\rho(A)\le\rk(u)=\iso(G)+1$.
\end{proof}

As a consequence of Lemma~\ref{lem:rho-min} and Theorem~\ref{thm:homology}, we obtain the depth
of every nonzero squarefree power of $I(G)$.

\begin{corollary}\label{cor:depth}
Let $G$ be a threshold graph and let $1\le k\le\nu(G)$. Then
\[
\depth\bigl(S/I(G)^{[k]}\bigr)=2k-1+\iso(G)\quad\text{and}\quad g_{I(G)}(k)=\iso(G).
\]
\end{corollary}

\begin{proof}
Theorem~\ref{thm:threshold-shifted} with $k=1$ shows that $I(G)$ is squarefree strongly stable
for the vicinal order. For $I=I(G)$ we have $d=2$ and $\mathcal F=E(G)$, so
$\mathcal F_k=\Mk_k(G)$, because $k$ pairwise disjoint edges form a $k$-matching whose vertex
set is their union. By Theorem~\ref{thm:homology},
\[
\depth\bigl(S/I(G)^{[k]}\bigr)=2k-2+\rho_{\min}(k)\quad\text{and}\quad
g_{I(G)}(k)=\rho_{\min}(k)-1.
\]
By Lemma~\ref{lem:rho-min}, $\rho_{\min}(k)=\iso(G)+1$. Substituting this value proves
$g_{I(G)}(k)=\iso(G)$ and $\depth(S/I(G)^{[k]})=2k-1+\iso(G)$.
\end{proof}

When $G$ has no isolated vertices, we have $b_n=1$, so $v_n$ is adjacent to every other vertex and
the equality $g_{I(G)}\equiv0$ in Corollary~\ref{cor:depth} is~\cite[Corollary 2.6]{EHHS2}.
In general, isolated vertices only adjoin free variables, each of which raises the depth by one.

As $I(G)$ is squarefree strongly stable for the vicinal order by
Theorem~\ref{thm:threshold-shifted}, Theorem~\ref{thm:vnumber} applied with $d=2$ shows that
$\vnum(I(G)^{[k]})=2k-1$, which is~\cite[Theorem 5.1]{Fic} when $k=1$. Together with
Corollaries~\ref{cor:betti} and~\ref{cor:depth}, this gives
$\vnum(I(G)^{[k]})=\reg(I(G)^{[k]})-1=\depth(S/I(G)^{[k]})-\iso(G)$.

We now compute the numbers $m_k(r)$ from the binary string. For $1\le r\le n+1$, set
$V_{\ge r}=\{u_r,\dots,u_n\}$ and $C_k(r)=|\{A\in\Mk_k(G):A\subseteq V_{\ge r}\}|$. Then
$m_k(r)=C_k(r)-C_k(r+1)$ for $1\le r\le n$.

\begin{lemma}\label{lem:dp}
Let $1\le r\le n+1$ and let $a_1<\cdots<a_m$ be the elements of $V_{\ge r}$, listed by
increasing index. For $1\le t\le m+1$ and integers $j,h$, let $N_t(j,h)$ be the number of
subsets $A\subseteq\{a_t,\dots,a_m\}$ with $|A|=j$ and $|A_1|-|A_0|=h$ which satisfy
\eqref{eq:ballot}. Then $N_{m+1}(0,0)=1$, $N_{m+1}(j,h)=0$ for $(j,h)\neq(0,0)$ and for
$1\le t\le m$,
\[
N_t(j,h)=\begin{cases}
N_{t+1}(j,h)+N_{t+1}(j-1,h-1)&\text{if }a_t\in O,\\[2pt]
N_{t+1}(j,h)+N_{t+1}(j-1,h+1)&\text{if }a_t\in Z\text{ and }h\ge0,\\[2pt]
N_{t+1}(j,h)&\text{if }a_t\in Z\text{ and }h<0.
\end{cases}
\]
Moreover, $N_t(j,h)=0$ unless $0\le h\le j$ and $C_k(r)=\sum_{h=0}^{2k}N_1(2k,h)$.
\end{lemma}

\begin{proof}
The initial values are clear. Fix $1\le t\le m$, let $A\subseteq\{a_t,\dots,a_m\}$ with
$a_t\in A$ and set $A'=A\setminus\{a_t\}$. Every element of $A'$ is larger than $a_t$.

Case 1. Suppose $a_t\in O$. Then $A_0=A'_0$ and for every $x\in A_0$ we have $x>a_t$. Hence the
two sides of \eqref{eq:ballot} at $x$ are the same for $A$ and for $A'$. Therefore, $A$
satisfies \eqref{eq:ballot} if and only if $A'$ does. Moreover, $|A_1|-|A_0|=|A'_1|-|A'_0|+1$.

Case 2. Suppose $a_t\in Z$. For $x\in A'_0$, the two sides of \eqref{eq:ballot} at $x$ are
again the same for $A$ and for $A'$. At $x=a_t$, the left side is $|A'_0|+1$ and the right side
is $|A'_1|$. Therefore, $A$ satisfies \eqref{eq:ballot} if and only if $A'$ does and
$|A_1|-|A_0|=|A'_1|-|A'_0|-1\ge0$.

Splitting the subsets of $\{a_t,\dots,a_m\}$ according to whether they contain $a_t$, the two
cases give the recurrence. If $A$ satisfies \eqref{eq:ballot} and $A_0\neq\emptyset$, then
\eqref{eq:ballot} at $x=\min A_0$ gives $|A_0|\le|A_1|$. Hence $0\le|A_1|-|A_0|\le|A|$, which
proves the vanishing statement. Finally, by Corollary~\ref{cor:matchable}, a $2k$-subset of
$V_{\ge r}$ is matchable if and only if it satisfies \eqref{eq:ballot} and hence
$C_k(r)=\sum_hN_1(2k,h)$.
\end{proof}

For fixed $r$, only the values $N_t(j,h)$ with $0\le h\le j\le2k$ are needed and each of them
requires at most one addition. Hence $C_k(r)$ is obtained in $O(nk^2)$ arithmetic operations and
all the numbers $m_k(r)=C_k(r)-C_k(r+1)$ and with them all the graded Betti numbers of
$I(G)^{[k]}$ given by Corollary~\ref{cor:betti}, are obtained from $b$ in $O(n^2k^2)$ arithmetic
operations. We implemented this procedure in Python. For every binary string of length at most
$11$ and every $1\le k\le\nu(G_b)$, the numbers $m_k(r)$ agree with a direct enumeration of the
matchable sets and for every binary string of length at most $9$, the resulting Betti numbers
agree with those computed from Hochster's formula over $\mathbb F_2$.

For $b=001011$, the numbers $m_k(r)$ and the Betti numbers given by Corollary~\ref{cor:betti}
are listed in Table~\ref{tab:ex1}. For instance, for $k=2$ seven generators contribute
$\binom2i$, four contribute $\binom1i$ and one contributes $\binom0i$ and hence $\beta_0=12$,
$\beta_1=7\binom21+4\binom11=18$ and $\beta_2=7\binom22=7$.

\begin{table}[ht]
\centering
\[
\begin{array}{c|ccccc|l}
k & m_k(1) & m_k(2) & m_k(3) & m_k(4) & m_k(5) &
\bigl(\beta_0,\beta_1,\dots\bigr)\text{ of }I(G)^{[k]}\\ \hline
1 & 2 & 3 & 3 & 2 & 1 & (11,\,25,\,24,\,11,\,2)\\
2 & 7 & 4 & 1 & 0 & 0 & (12,\,18,\,7)\\
3 & 1 & 0 & 0 & 0 & 0 & (1)
\end{array}
\]
\caption{The numbers $m_k(r)$ and the Betti numbers
$\beta_i(I(G)^{[k]})=\beta_{i,i+2k}(I(G)^{[k]})$ for $b=001011$.}
\label{tab:ex1}
\end{table}

\section{Krull dimension and Cohen-Macaulay squarefree powers}\label{sec:CM}
For the rest of the paper, $G=G_b$ is a threshold graph on $[n]$ and $1\le k\le\nu(G)$. Then
$G$ has an edge and we set $\lambda=\max\{j:b_j=1\}$ and $\iota=\iso(G)=n-\lambda$.
A $k$-matching covers $2k$ non-isolated vertices and by \eqref{eq:isolated} these lie in
$\{v_1,\dots,v_\lambda\}$. Hence
\begin{equation}\label{eq:lambda}
\lambda\ge2k.
\end{equation}
For $\sigma\in[n]$, we set
\[
Z(\sigma)=|\{j\ge\sigma:b_j=0\}|,\qquad O(\sigma)=|\{j\ge\sigma:b_j=1\}|.
\]
By \eqref{eq:isolated}, the zero vertex $v_\sigma$ has a neighbor exactly when $\sigma\le\lambda$. We
set
\[
Z'=\{\sigma\in Z:\sigma\le\lambda\},\qquad z'(\sigma)=|\{y\in Z':y\ge\sigma\}|\quad(\sigma\in Z'),
\]
\begin{equation}\label{eq:kappa}
Q_k=\max_{\sigma\in Z'}\bigl(z'(\sigma)+\min(k,\lfloor\sigma/2\rfloor)\bigr),\qquad
\kappa(G)=\max_{\sigma\in Z'}\bigl(z'(\sigma)+\lfloor\sigma/2\rfloor\bigr).
\end{equation}
Since $G$ has an edge, $v_1$ is adjacent to $v_\lambda$ and hence $1\in Z'$. In particular,
$Z'\neq\emptyset$ and $\kappa(G)\ge z'(1)=|Z'|\ge1$.

\begin{lemma}\label{lem:nu-le}
Let $W\subseteq[n]$, $W_0=W\cap Z$, $W_1=W\cap O$ and $W_{<x}=\{y\in W:y<x\}$. Then
$\nu(G[W])\le k-1$ if and only if either $|W|\le2k-1$ or there exists $x\in W_0$ such that
$|W_{<x}|+2|\{y\in W_1:y>x\}|\le2k-1$.
\end{lemma}

\begin{proof}
Let $x\in W_0$. Since $x\notin W_1$, every element of $W$ which is at least $x$ lies either in
$\{y\in W_0:y\ge x\}$ or in $\{y\in W_1:y>x\}$. Hence
\[
|W|=|W_{<x}|+|\{y\in W_0:y\ge x\}|+|\{y\in W_1:y>x\}|.
\]
As noted after Definition~\ref{def:deficiency},
$\delta_W(x)=|\{y\in W_0:y\ge x\}|-|\{y\in W_1:y>x\}|$. Subtracting, we obtain
\begin{equation}\label{eq:budget}
|W|-\delta_W(x)=|W_{<x}|+2|\{y\in W_1:y>x\}|.
\end{equation}
Theorem~\ref{thm:matching-number} gives $\nu(G[W])=\lfloor(|W|-D(W))/2\rfloor$, so
$\nu(G[W])\le k-1$ is equivalent to $|W|-D(W)\le2k-1$. By Definition~\ref{def:deficiency},
\[
|W|-D(W)=\min\Bigl(|W|,\ \min_{x\in W_0}\bigl(|W|-\delta_W(x)\bigr)\Bigr),
\]
where the inner minimum is $+\infty$ if $W_0=\emptyset$. Therefore, $|W|-D(W)\le2k-1$ if and
only if either $|W|\le2k-1$ or $|W|-\delta_W(x)\le2k-1$ for some $x\in W_0$. By
\eqref{eq:budget}, the latter condition is $|W_{<x}|+2|\{y\in W_1:y>x\}|\le2k-1$.
\end{proof}

\begin{lemma}\label{lem:type2}
Let $\sigma\in Z$ and set
\[
c_\sigma=\min(\sigma-1,\,2k-1),\qquad
q_\sigma=\min\Bigl(O(\sigma),\ \Bigl\lfloor\frac{2k-1-c_\sigma}{2}\Bigr\rfloor\Bigr).
\]
Then the largest cardinality of a set $W\subseteq[n]$ with $\sigma\in W$ and
\begin{equation}\label{eq:type2}
|\{y\in W:y<\sigma\}|+2\,|\{y\in W\cap O:y>\sigma\}|\le2k-1
\end{equation}
is $Z(\sigma)+c_\sigma+q_\sigma$.
\end{lemma}

\begin{proof}
Since $b_\sigma=0$, we have $Z(\sigma)\ge1$ and every one vertex $y$ with $y\ge\sigma$
satisfies $y>\sigma$. Let $W\subseteq[n]$ with $\sigma\in W$ and set
\[
c=|\{y\in W:y<\sigma\}|,\qquad q=|\{y\in W\cap O:y>\sigma\}|,\qquad
z=|\{y\in W\cap Z:y\ge\sigma\}|.
\]
Then $|W|=c+q+z$, $c\le\sigma-1$, $q\le O(\sigma)$ and $1\le z\le Z(\sigma)$ and $W$ satisfies
\eqref{eq:type2} if and only if $c+2q\le2k-1$. Conversely, let $c,q\ge0$ be integers with
$c\le\sigma-1$, $q\le O(\sigma)$ and $c+2q\le2k-1$. Let $W$ be the union of $c$ elements of
$[\sigma-1]$, $q$ one vertices larger than $\sigma$ and all the $Z(\sigma)$ zero vertices which
are at least $\sigma$. Then $\sigma\in W$, $W$ satisfies \eqref{eq:type2} and
$|W|=Z(\sigma)+c+q$. So the required largest cardinality equals $Z(\sigma)+\max(c+q)$, with the
maximum over the integers $c,q\ge0$ with $c\le\sigma-1$, $q\le O(\sigma)$ and
$c+2q\le2k-1$.

It remains to show that this maximum is $c_\sigma+q_\sigma$. Since $0\le c_\sigma\le2k-1$, we have
$0\le2\lfloor(2k-1-c_\sigma)/2\rfloor\le2k-1-c_\sigma$ and hence $(c_\sigma,q_\sigma)$ satisfies the
constraints. Now, let $(c,q)$ satisfy the constraints. Since $c\le\sigma-1$ and
$c\le c+2q\le2k-1$, we have $c\le c_\sigma$. If $q\le q_\sigma$, then
$c+q\le c_\sigma+q_\sigma$. Otherwise $q_\sigma<q\le O(\sigma)$, so that
$q_\sigma=\lfloor(2k-1-c_\sigma)/2\rfloor$ and hence $c_\sigma+2q_\sigma\ge2k-2$. Therefore,
\[
c+q=(c+2q)-q\le2k-1-(q_\sigma+1)\le c_\sigma+q_\sigma .
\]
\end{proof}

By \eqref{eq:dim}, the Krull dimension of $S/I(G)^{[k]}$ is the largest size of a vertex set
without $k$-matchings. Lemmas~\ref{lem:nu-le} and~\ref{lem:type2} reduce this to a maximization
over the zero vertices of $G$, which leads to the following closed formula.

\begin{theorem}\label{thm:dim}
Let $G=G_b$ be a threshold graph on $[n]$ and let $1\le k\le\nu(G)$. Then
\[
\dim S/I(G)^{[k]}=\iso(G)+k-1+\max(k,Q_k).
\]
\end{theorem}

\begin{proof}
By \eqref{eq:dim} and Lemma~\ref{lem:nu-le}, $\dim S/I(G)^{[k]}$ is the maximum of $|W|$ over
the sets $W\subseteq[n]$ with $|W|\le2k-1$ and over the sets $W$ which contain some
$\sigma\in Z$ and satisfy \eqref{eq:type2} for this $\sigma$. Since $2k\le2\nu(G)\le n$, the
first kind of sets contributes $2k-1$. Therefore, by Lemma~\ref{lem:type2},
\begin{equation}\label{eq:dimT}
\dim S/I(G)^{[k]}=\max\Bigl(2k-1,\ \max_{\sigma\in Z}T(\sigma)\Bigr),\qquad
T(\sigma)=Z(\sigma)+c_\sigma+q_\sigma .
\end{equation}
Since $\nu(G)\ge k$, the set $[n]$ contains the vertex set of a $k$-matching and hence
$\dim S/I(G)^{[k]}\le n-1$ by \eqref{eq:dim}. In particular, $T(\sigma)\le n-1$ for all
$\sigma\in Z$. We also need two facts.
\begin{enumerate}
\item[(a)] If $\sigma\in Z'$, then $Z(\sigma)=z'(\sigma)+\iota$ and
$O(\sigma)=\lambda-\sigma+1-z'(\sigma)$, since all the vertices $v_j$ with $j>\lambda$ are zero
vertices.
\item[(b)] If $\sigma\le2k-1$, then $c_\sigma=\sigma-1$ and
$\lfloor(2k-1-c_\sigma)/2\rfloor=k-\lceil\sigma/2\rceil$.
\end{enumerate}
We now compute $T(\sigma)$ in the following three cases, which are disjoint and cover $Z$.

Case 1. Suppose $\sigma\in Z\setminus Z'$, i.e., $\sigma>\lambda$. Then all the vertices $v_j$
with $j\ge\sigma$ are zero vertices and hence $Z(\sigma)=n-\sigma+1$. By \eqref{eq:lambda},
$\sigma-1\ge\lambda\ge2k$ and hence $c_\sigma=2k-1$ and $q_\sigma=0$. Therefore,
$T(\sigma)=n-\sigma+2k\le\iota+2k-1$ and equality holds for $\sigma=\lambda+1$.

Case 2. Suppose $\sigma\in Z'$ and $\sigma\ge2k$. Then $c_\sigma=2k-1$, $q_\sigma=0$ and
$\lfloor\sigma/2\rfloor\ge k$. By (a),
\[
T(\sigma)=\iota+k-1+z'(\sigma)+k=\iota+k-1+z'(\sigma)+\min(k,\lfloor\sigma/2\rfloor).
\]

Case 3. Suppose $\sigma\in Z'$ and $\sigma\le2k-1$. Then $\lfloor\sigma/2\rfloor\le k-1$. By (a)
and (b),
\[
T(\sigma)=z'(\sigma)+\iota+\sigma-1+\min\bigl(O(\sigma),\,k-\lceil\sigma/2\rceil\bigr).
\]
If the minimum were $O(\sigma)$, then (a) would give $T(\sigma)=\iota+\lambda=n$, which is
impossible. Hence
$T(\sigma)=z'(\sigma)+\iota+k-1+\lfloor\sigma/2\rfloor
=\iota+k-1+z'(\sigma)+\min(k,\lfloor\sigma/2\rfloor)$.

By Cases 2 and 3,
\begin{equation}\label{eq:Tsigma}
T(\sigma)=\iota+k-1+z'(\sigma)+\min(k,\lfloor\sigma/2\rfloor)\quad\text{for all }\sigma\in Z',
\end{equation}
and hence $\max_{\sigma\in Z'}T(\sigma)=\iota+k-1+Q_k$. By Case 1,
$\max_{\sigma\in Z\setminus Z'}T(\sigma)=\iota+2k-1$ if $\iota\ge1$ and $Z\setminus Z'=\emptyset$
if $\iota=0$. In both cases, \eqref{eq:dimT} gives
\[
\dim S/I(G)^{[k]}=\max\bigl(\iota+2k-1,\ \iota+k-1+Q_k\bigr)=\iota+k-1+\max(k,Q_k).
\]
\end{proof}

Comparing the dimension in Theorem~\ref{thm:dim} with the depth in Corollary~\ref{cor:depth},
we can now determine exactly which squarefree powers of $I(G)$ are Cohen-Macaulay. This is the
main result of the paper.

\begin{theorem}\label{thm:kappa}
Let $G=G_b$ be a threshold graph and let $1\le k\le\nu(G)$. Then $S/I(G)^{[k]}$ is
Cohen-Macaulay if and only if $k\ge\kappa(G)$.
\end{theorem}

\begin{proof}
By Corollary~\ref{cor:depth} and Theorem~\ref{thm:dim},
\[
\dim S/I(G)^{[k]}-\depth\bigl(S/I(G)^{[k]}\bigr)=\max(k,Q_k)-k.
\]
Thus $S/I(G)^{[k]}$ is Cohen-Macaulay precisely when $Q_k\le k$. It remains to prove that
$Q_k\le k$ if and only if $\kappa(G)\le k$. If $\kappa(G)\le k$, then
$z'(\sigma)+\min(k,\lfloor\sigma/2\rfloor)\le z'(\sigma)+\lfloor\sigma/2\rfloor\le k$ for all
$\sigma\in Z'$ and hence $Q_k\le k$. Conversely, assume that $Q_k\le k$ and let $\sigma\in Z'$.
Then $z'(\sigma)+\min(k,\lfloor\sigma/2\rfloor)\le Q_k\le k$. Since $z'(\sigma)\ge1$, we get
$\min(k,\lfloor\sigma/2\rfloor)\le k-1$ and hence $\min(k,\lfloor\sigma/2\rfloor)=\lfloor\sigma/2\rfloor$.
Therefore, $z'(\sigma)+\lfloor\sigma/2\rfloor\le k$ for all $\sigma\in Z'$, that is,
$\kappa(G)\le k$.
\end{proof}

As a consequence of Theorem~\ref{thm:kappa}, we obtain the following description of the
Cohen-Macaulay squarefree powers of $I(G)$.

\begin{corollary}\label{cor:kappa}
Let $G=G_b$ be a threshold graph with at least one edge. Then the following hold.
\begin{enumerate}
\item[(1)] The set of all $k\in[1,\nu(G)]$ such that $S/I(G)^{[k]}$ is Cohen-Macaulay is
$[\kappa(G),\nu(G)]$.
\item[(2)] $S/I(G)^{[\nu(G)]}$ is Cohen-Macaulay if and only if $\kappa(G)\le\nu(G)$.
\item[(3)] The following are equivalent:
\begin{enumerate}
\item[(i)] $S/I(G)$ is Cohen-Macaulay.
\item[(ii)] $S/I(G)^{[k]}$ is Cohen-Macaulay for all $1\le k\le\nu(G)$.
\item[(iii)] $\kappa(G)=1$.
\item[(iv)] $b=0\,1^{\ell}\,0^{\iso(G)}$, that is, $G$ is the disjoint union of $K_{\ell+1}$
and $\iso(G)$ isolated vertices.
\end{enumerate}
\end{enumerate}
\end{corollary}

\begin{proof}
Parts (1) and (2) follow from Theorem~\ref{thm:kappa}. Since $\nu(G)\ge1$,
Theorem~\ref{thm:kappa} shows that both (i) and (ii) are equivalent to $\kappa(G)\le1$. As
$\kappa(G)\ge1$, this is (iii). If $\kappa(G)=1$, then $|Z'|\le\kappa(G)=1$ and since $1\in Z'$,
we get $Z'=\{1\}$. Thus $b_j=1$ for $2\le j\le\lambda$ and hence
$b=0\,1^{\lambda-1}\,0^{n-\lambda}$. Here $\ell=\lambda-1$ and $\iso(G)=n-\lambda$, which is (iv).
Conversely, if $b=0\,1^{\ell}\,0^{\iso(G)}$, then $Z'=\{1\}$ and
$\kappa(G)=z'(1)+\lfloor1/2\rfloor=1$.
\end{proof}

Adding isolated vertices only adjoins free variables and this does not affect the
Cohen-Macaulay property. Thus, for threshold graphs, Corollary~\ref{cor:kappa}(3) recovers the results of~\cite{HHZ}
and~\cite[Theorem 3.1]{FM} and Corollary~\ref{cor:kappa}(2) recovers~\cite[Theorem 1.8]{FM}.

Applying Theorem~\ref{thm:CMcrit} to the edge ideal $I(G)$, we obtain the following
consequence, which expresses the Cohen-Macaulay property of $S/I(G)^{[k]}$ in terms of vertex
sets of $G$.

\begin{corollary}\label{cor:CMsets}
Let $G$ be a threshold graph and let $1\le k\le\nu(G)$. Then $S/I(G)^{[k]}$ is Cohen-Macaulay
if and only if every set of $\iso(G)+2k$ vertices of $G$ contains the vertex set of a
$k$-matching of $G$.
\end{corollary}

\begin{proof}
Taking $k=1$ in Theorem~\ref{thm:threshold-shifted}, we see that $I(G)$ is squarefree strongly
stable for the vicinal order. Here $d=2$, $\mathcal F=E(G)$ and
$\mathcal F_k=\Mk_k(G)$. By Lemma~\ref{lem:rho-min}, $\rho_{\min}(k)=\iso(G)+1$ and hence
$\theta_k=2k-1+\iso(G)$ in Theorem~\ref{thm:CMcrit}. Moreover, a set contains $k$ pairwise
disjoint edges if and only if it contains the vertex set of a $k$-matching. Therefore, the
equivalence (a)$\Leftrightarrow$(b) of Theorem~\ref{thm:CMcrit}, applied to $I=I(G)$, is the
stated equivalence.
\end{proof}

The vertex sets that violate the condition of Corollary~\ref{cor:CMsets} can be described
explicitly. For $\sigma\in Z'$, let $c_\sigma$ and $q_\sigma$ be as in Lemma~\ref{lem:type2} and
let $W_\sigma(k)$ be the union of the set of isolated vertices of $G$, the set of zero vertices
$v_j$ with $\sigma\le j\le\lambda$, the set $\{v_1,\dots,v_{c_\sigma}\}$ and the set of the
$q_\sigma$ one vertices of smallest index larger than $\sigma$. Since $c_\sigma\le\sigma-1$ and
$q_\sigma\le O(\sigma)$, these four sets are pairwise disjoint and $W_\sigma(k)$ is well defined.
The following is a consequence of Lemmas~\ref{lem:nu-le} and~\ref{lem:type2} and of the proof
of Theorem~\ref{thm:dim}.

\begin{corollary}\label{cor:obstruction}
Let $G=G_b$ be a threshold graph, let $1\le k\le\nu(G)$ and let $\sigma\in Z'$. Then
$\nu(G[W_\sigma(k)])\le k-1$ and
\[
|W_\sigma(k)|-\depth\bigl(S/I(G)^{[k]}\bigr)=e_\sigma(k),\qquad\text{where}\quad
e_\sigma(k)=z'(\sigma)+\min(k,\lfloor\sigma/2\rfloor)-k.
\]
Moreover, the following hold.
\begin{enumerate}
\item[(1)] $e_\sigma(k)>0$ if and only if $k<z'(\sigma)+\lfloor\sigma/2\rfloor$.
\item[(2)] If $k+1\le\nu(G)$, then $e_\sigma(k+1)\le e_\sigma(k)$.
\item[(3)] $\dim S/I(G)^{[k]}-\depth\bigl(S/I(G)^{[k]}\bigr)=\max\bigl(0,\max_{\sigma\in Z'}
e_\sigma(k)\bigr)$.
\end{enumerate}
\end{corollary}

\begin{proof}
The zero vertices $v_j$ with $j\ge\sigma$ are the $z'(\sigma)$ non-isolated ones and the $\iota$
isolated ones. Hence $W_\sigma(k)$ is the set constructed in the proof of
Lemma~\ref{lem:type2} with $c=c_\sigma$ and $q=q_\sigma$. Thus $\sigma\in W_\sigma(k)$, the set
$W_\sigma(k)$ satisfies \eqref{eq:type2} and $|W_\sigma(k)|=Z(\sigma)+c_\sigma+q_\sigma=T(\sigma)$.
By Lemma~\ref{lem:nu-le}, $\nu(G[W_\sigma(k)])\le k-1$. By \eqref{eq:Tsigma} and
Corollary~\ref{cor:depth},
\[
|W_\sigma(k)|-\depth\bigl(S/I(G)^{[k]}\bigr)
=\iota+k-1+z'(\sigma)+\min(k,\lfloor\sigma/2\rfloor)-(\iota+2k-1)=e_\sigma(k).
\]

(1) If $k\le\lfloor\sigma/2\rfloor$, then $e_\sigma(k)=z'(\sigma)>0$ and
$k<z'(\sigma)+\lfloor\sigma/2\rfloor$ holds as well. If $k>\lfloor\sigma/2\rfloor$, then
$e_\sigma(k)=z'(\sigma)+\lfloor\sigma/2\rfloor-k$ and this is positive exactly when
$k<z'(\sigma)+\lfloor\sigma/2\rfloor$.

(2) If $k+1\le\lfloor\sigma/2\rfloor$, then $e_\sigma(k)=e_\sigma(k+1)=z'(\sigma)$. Otherwise
$k\ge\lfloor\sigma/2\rfloor$ and
$e_\sigma(k+1)=z'(\sigma)+\lfloor\sigma/2\rfloor-k-1=e_\sigma(k)-1$.

(3) By the definition of $Q_k$, we have $Q_k-k=\max_{\sigma\in Z'}e_\sigma(k)$. Hence, by
Theorem~\ref{thm:dim} and Corollary~\ref{cor:depth},
\[
\dim S/I(G)^{[k]}-\depth\bigl(S/I(G)^{[k]}\bigr)=\max(k,Q_k)-k
=\max\Bigl(0,\ \max_{\sigma\in Z'}e_\sigma(k)\Bigr).
\]
\end{proof}

By Corollary~\ref{cor:kappa}(1), the Cohen-Macaulay squarefree powers of $I(G)$ are determined
by the two invariants $\kappa(G)$ and $\nu(G)$. We show that these invariants can take any pair
of positive integer values.

\begin{corollary}\label{cor:realize}
For all integers $a,c\ge1$, there is a threshold graph $G$ with $\kappa(G)=a$ and
$\nu(G)=c$. In particular, if $a\le c$, then $S/I(G)^{[k]}$ is Cohen-Macaulay exactly for
$a\le k\le c$ and if $a>c$, then no squarefree power of $I(G)$ is Cohen-Macaulay.
\end{corollary}

\begin{proof}
Let $b=0^s1^r$ with $r,s\ge1$ and $n=r+s$, so that $G_b$ is the complete split graph
$K_r*\overline{K_s}$. Then $\iota=0$, $Z'=[s]$ and $z'(\sigma)=s-\sigma+1$. Since
$\lfloor\sigma/2\rfloor\le\sigma-1$, we have $z'(\sigma)+\lfloor\sigma/2\rfloor\le s$ for all
$\sigma\in Z'$, with equality for $\sigma=1$ and hence $\kappa(G_b)=s$. If $1\le x\le s$,
then $\delta_{[n]}(x)=(s-x+1)-r\le s-r$, with equality for $x=1$. For $s<x\le n+1$, we have
$\delta_{[n]}(x)=-(n+1-x)\le0$. Hence $D([n])=\max(0,s-r)$ and by Corollary~\ref{cor:nu},
$\nu(G_b)=\lfloor(r+s)/2\rfloor$ if $s\le r$ and $\nu(G_b)=r$ if $s>r$. If $a\le c$, we take
$s=a$ and $r=2c-a$. Then $r\ge c\ge s$ and hence $\nu(G_b)=\lfloor2c/2\rfloor=c$. If $a>c$, we
take $s=a$ and $r=c$. Then $s>r$ and hence $\nu(G_b)=c$. The remaining statements follow from
Corollary~\ref{cor:kappa}(1).
\end{proof}

For $b=0^s1^r$ as in the proof above, we also have $Q_k=s$ for every $1\le k\le\nu(G_b)$ and
Theorem~\ref{thm:dim} gives $\dim S/I(G_b)^{[k]}=k-1+\max(k,s)$, in accordance
with~\cite[Theorem 7.15]{WS}.

Table~\ref{tab:kappa} lists four binary strings. For instance, for $b=0110100$ we have
$\lambda=5$, $\iso(G)=2$ and $Z'=\{1,4\}$, with $z'(1)+\lfloor1/2\rfloor=2$ and
$z'(4)+\lfloor4/2\rfloor=3$. Hence $\kappa(G)=3>2=\nu(G)$ and no squarefree power of $I(G)$ is
Cohen-Macaulay.

\begin{table}[ht]
\centering
\[
\begin{array}{c|c|c|c|c}
b & Z' & \nu(G) & \kappa(G) & \{k:S/I(G)^{[k]}\text{ is Cohen-Macaulay}\}\\ \hline
0011 & \{1,2\} & 2 & 2 & \{2\}\\
001111 & \{1,2\} & 3 & 2 & \{2,3\}\\
001011 & \{1,2,4\} & 3 & 3 & \{3\}\\
0110100 & \{1,4\} & 2 & 3 & \emptyset
\end{array}
\]
\caption{The invariant $\kappa(G)$ and the Cohen-Macaulay squarefree powers.}
\label{tab:kappa}
\end{table}

If $G$ is not a threshold graph, then the set of all $k$ with $S/I(G)^{[k]}$ Cohen-Macaulay
need not be of the form $[\kappa,\nu(G)]$. For example, $G=K_3\sqcup K_2$ is
chordal and $S/I(G)$ is Cohen-Macaulay, see~\cite{HHZ}. If $K_2$ has vertices $v_4,v_5$, then
$I(G)^{[2]}=x_4x_5\,I(K_3)$ and this ideal is the irredundant intersection
$(x_4)\cap(x_5)\cap(x_1,x_2)\cap(x_1,x_3)\cap(x_2,x_3)$. Hence $S/I(G)^{[2]}$ has the
associated primes $(x_4)$ and $(x_1,x_2)$, whose heights differ, so it is not Cohen-Macaulay.
Thus, although $\nu(G)=2$, the ring $S/I(G)^{[k]}$ is Cohen-Macaulay for $k=1$ only.

\bigskip


\end{document}